\documentclass[11pt,a4paper,twoside]{article}
\usepackage[T1]{fontenc}
\usepackage{lmodern}
\usepackage[margin=24mm,headheight=14pt,headsep=6mm,footskip=12mm]{geometry}
\usepackage{amsmath,amssymb,amsthm,mathtools,booktabs}
\usepackage{microtype,needspace,etoolbox,fancyhdr}
\usepackage[font=small,labelfont=bf,labelsep=period,hypcap=false]{caption}

\usepackage[unicode,hidelinks,bookmarksnumbered]{hyperref}
\numberwithin{equation}{section}
\newtheorem{theorem}{Theorem}[section]
\newtheorem{lemma}[theorem]{Lemma}
\newtheorem{proposition}[theorem]{Proposition}
\newtheorem{corollary}[theorem]{Corollary}
\BeforeBeginEnvironment{theorem}{\Needspace{3\baselineskip}}
\BeforeBeginEnvironment{lemma}{\Needspace{5\baselineskip}}
\BeforeBeginEnvironment{proposition}{\Needspace{5\baselineskip}}
\BeforeBeginEnvironment{corollary}{\Needspace{5\baselineskip}}
\DeclareMathOperator{\Aut}{Aut}
\newcommand{\D}{\mathbin{\triangle}}
\newcommand{\Ham}{d_{\mathrm H}}
\newcommand{\caseof}[1]{\par\smallskip\noindent\textit{#1}\enspace}
\allowdisplaybreaks[1]
\hypersetup{pdftitle={Classification of cubic vertex-transitive ℓ₁-graphs},
 pdfauthor={Guangfu Wang},pdfsubject={Metric graph theory},
 pdfkeywords={cubic graph, vertex-transitive graph, L1-embedding, partial cube, girth}}
\begin{document}
\thispagestyle{plain}
\setlength{\abovedisplayskip}{7pt plus 2pt minus 2pt}
\setlength{\abovedisplayshortskip}{3pt plus 1pt}
\setlength{\belowdisplayshortskip}{4pt plus 1pt}
\setlength{\belowdisplayskip}{\abovedisplayskip}
\begin{center}
{\LARGE\bfseries Classification of cubic vertex-transitive $\ell_1$-graphs\par}
\vspace{3.5mm}
{\large Guangfu Wang\par}
\vspace{2mm}
{\small\itshape School of Mathematics and Information Sciences, Yantai University,\\
30 Qingquan Road, Yantai, Shandong 264005, China\par}
\vspace{1.5mm}
{\small\href{mailto:gfwang@ytu.edu.cn}{\texttt{gfwang@ytu.edu.cn}}\par}
\end{center}
\begin{abstract}
We prove that a finite connected nonbipartite cubic vertex-transitive
graph admits an isometric embedding in $\ell_1$ if and only if it is
an odd prism, $K_4$, the Petersen graph or the dodecahedral graph.
Together with Marc's classification of cubic vertex-transitive partial
cubes, this gives all finite connected cubic vertex-transitive
$\ell_1$-graphs. Only the Petersen and Desargues graphs are nonplanar.
We also prove that every finite connected cubic $\ell_1$-graph has
girth at most seven. The proof uses the extension of geodesics and
the intersections of coordinate sets on odd cycles. For the graphs
in the classification we determine which edge deletions preserve
$\ell_1$-embeddability and which preserve negative type.
Finally, we construct cubic vertex-transitive graphs in which balls
of logarithmic radius embed isometrically in $\ell_1$, while a single
map on all these balls requires logarithmic distortion. For
M\"obius ladders we determine the least distortion at every radius.
\end{abstract}

\section{Introduction}\label{sec:intro}
All graphs are finite, simple and connected unless stated otherwise.
We denote the distance between two vertices $u,v$ of a graph $G$ by
$d_G(u,v)$, or simply by $d(u,v)$. We call $G$ an \emph{$\ell_1$-graph}
if its path metric embeds isometrically in $\ell_1$. By Roth and
Winkler~\cite{RothWinkler}, a bipartite graph is an $\ell_1$-graph
if and only if it is a \emph{partial cube}, that is, an isometric
subgraph of a hypercube.

In 2005 Klav\v zar~\cite{Klavzar} asked whether the Desargues graph
is the only nonplanar cubic partial cube. For the general problem
see Knauer and Marc~\cite[Section~6.1]{KM}. Marc~\cite[Theorem~1.1]{Marc}
answered the question in the affirmative for vertex-transitive graphs
by classifying all cubic vertex-transitive partial cubes. His theorem
therefore settles the bipartite case of the classification of cubic
vertex-transitive $\ell_1$-graphs.

The Desargues graph is the canonical bipartite double cover of the
Petersen graph~\cite[Proposition~3.8.1(v)]{BH}. The latter is itself
a nonplanar $\ell_1$-graph. Are there any other nonplanar cubic
vertex-transitive $\ell_1$-graphs? We answer this question by
classifying all nonbipartite cubic vertex-transitive $\ell_1$-graphs.

We call the prism $C_m\square K_2$, $m\ge3$, odd or even according
to the parity of $m$. Its edges between the two layers are called
\emph{rungs}.
\begin{theorem}\label{main}
A finite connected nonbipartite cubic vertex-transitive graph is an
$\ell_1$-graph if and only if it is an odd prism, $K_4$, the Petersen
graph or the dodecahedral graph.
\end{theorem}

Marc~\cite[Theorem~2.10]{MarcG} proved that a finite partial cube
of minimum degree at least three has girth at most six. The following
bound plays a similar role in our proof.
\begin{theorem}\label{largebound}
Every finite connected cubic $\ell_1$-graph has girth at most seven.
\end{theorem}

\begin{corollary}\label{all}
The finite connected cubic vertex-transitive $\ell_1$-graphs are the
prisms together with $K_4$, the Petersen graph, the
dodecahedral graph, the Desargues graph, the cubic permutahedron,
the truncated cuboctahedral graph and the truncated icosidodecahedral
graph. Of these, only the Petersen and Desargues graphs are nonplanar.
\end{corollary}

Thus there are just seven graphs apart from the prisms.
The embeddings of the graphs in Theorem~\ref{main} are known.
The distance-regular graphs in Corollary~\ref{all} are $K_4$, the
cube and the Petersen, Desargues and dodecahedral graphs
\cite[Fact~(5.6)]{DezaLaurent}. For planar graphs compare Fleischner
and Imrich~\cite[Theorem~3]{FI} with Deza and Shtogrin~\cite[Theorems~1
and~2]{DS} and Deza and Pasechnik~\cite[Section~4]{DP}.
For cubic vertex-transitive graphs of girth at most five see
\cite{EJS,PV}. At girth six Poto\v cnik and Vidali~\cite[Theorem~1]{PV6}
obtain toroidal hexagonal maps, two types of truncations and the
Desargues graph. Deza and Shpectorov~\cite{Polyhex} classified the
embeddable closed polyhexes. At girth seven Lek\v se and
Toledo~\cite[Theorem~1]{LT} give five possible triples of heptagon
counts at a vertex. Our proof for girths six and seven is independent
of these classifications.

In a partial cube each edge changes one binary coordinate.
For the role of convex cycles in regular partial cubes see
Xie, Feng and Xu~\cite{XX}. Wang~\cite[Theorem~1.1]{Wang} and
Huang, Xie and Xu~\cite[Theorem~1.3]{HXX} proved that every finite
regular partial cube of girth six is a middle-level graph.
We use the idea of extending a unique
geodesic~\cite{MarcG,Wang}. In a $K_4$-free $\ell_1$-graph each edge
can be represented by a pair of coordinates. Two such pairs which
meet need not coincide. When an extension fails, equality of the
pairs gives a convex even cycle, while an intersection in one
coordinate gives a convex odd cycle. The latter possibility is
the main difficulty.

Sections~\ref{sec:tri} and~\ref{sec:small} deal with triangles,
squares and pentagons. In Sections~\ref{sec:exits} and~\ref{sec:large}
we prove Theorem~\ref{largebound}. After Section~\ref{sec:middle}
only two configurations involving pentagons or heptagons remain.
In Section~\ref{sec:layers} a minimal set of coordinates outside
an odd cycle gives two paths starting at adjacent vertices of the
cycle. Comparing the paths in opposite directions in
Section~\ref{sec:final} forces arbitrarily long geodesics. Our proof of the nonbipartite case uses no computer enumeration.

Bre\v sar, Klav\v zar, Lipovec and Mohar~\cite[p.~63]{BKLM} asked
whether deleting any edge of a cubic partial cube destroys the
partial cube property. This is known for the bipartite graphs in
Corollary~\ref{all} by~\cite[p.~141, Lemma~2.1]{KL} and
\cite[pp.~62--63]{BKLM}. A five-point obstruction then follows from
Avis~\cite[Corollary~2.2]{Avis}. In Section~\ref{sec:examples} we
consider all graphs in the list, taking distances in the graph
after deletion. Recall that a metric with distance matrix $M$ has
\emph{negative type} if $a^{\mathsf T}Ma\le0$ whenever $\sum_i a_i=0$.
The pentagonal inequality is given in~\eqref{eq:pentagon}.

\begin{theorem}\label{delete}
Let $G$ be a finite connected cubic vertex-transitive $\ell_1$-graph
and $e\in E(G)$. Then $G-e$ is connected. It is an $\ell_1$-graph
if and only if it is outerplanar. This happens precisely when
$G\cong K_4$ or when $G$ is the triangular prism and $e$ is a rung.
The metric of $G-e$ has negative type precisely in these cases and
when $G$ is the Petersen graph. Whenever $G-e$ is not an $\ell_1$-graph,
five vertices violate the pentagonal inequality. If negative type
fails, the same five vertices can be chosen to witness both failures.
\end{theorem}

Finiteness is essential. For $m\ge7$ the graph of the regular
hyperbolic tiling $\{m,3\}$ is cubic and vertex-transitive. It embeds
in an integer lattice at scale two for odd $m$ and at scale one for
even $m$~\cite[Theorem~1(iii)]{DST}. Taking $m=7$ and $9$ gives
counterexamples to the infinite versions of Theorems~\ref{main}
and~\ref{largebound}, respectively. How large a part of a finite
graph must one examine to detect failure of $\ell_1$-embeddability?
In Sections~\ref{sec:local} and~\ref{sec:mobius} we consider this
question for finite quotients of these tilings and for M\"obius
ladders. Appendices~\ref{sec:affine} and~\ref{sec:pairs} concern
the cuts and the coordinate pairs of the embeddings.

\section{Preliminaries}\label{sec:scale}
Write $g,q$ for the girth and odd girth of $G$, with $q=\infty$
for bipartite graphs, and $\Aut(G)$ for its automorphism group.
An \emph{arc} is an oriented edge and a \emph{turn} is an unordered
pair of incident edges. A subgraph is \emph{isometric} if it preserves
distances, and \emph{convex} if it contains every geodesic (shortest
path) between its vertices.

\subsection{Cuts and distortion}\label{sec:dist}
A \emph{cut} $B$ is an unordered bipartition into nonempty shores.
Let $\delta_B(x,y)$ be one if $B$ separates $x,y$ and zero otherwise.
By~\cite[Fact~(4.1)]{DezaLaurent}, a finite pseudometric is induced
by a map into $\ell_1$ if and only if it has a representation
\begin{equation}\label{eq:cuts}
 d=\sum_B w_B\delta_B,\qquad w_B\ge0.
\end{equation}
Here equal images may be identified. A cut is \emph{positive} if
$w_B>0$ and the metric is \emph{$\ell_1$-rigid} if the weights are
unique~\cite[Fact~(4.3)]{DezaLaurent}. For a shore $S$ and a zero-sum
vector $a$, $a^{\mathsf T}\delta_B a=-2(\sum_{i\in S}a_i)^2$.
Thus $\ell_1$ metrics have negative type. They also satisfy the
pentagonal inequality~\cite[Corollary~1.2]{Avis}
\begin{equation}\label{eq:pentagon}
 L:=\sum_{1\le i<j\le3}d(a_i,a_j)+d(b_1,b_2)
 \ \le\ \sum_{i=1}^3\sum_{j=1}^2d(a_i,b_j)=:R .
\end{equation}
We call $L-R$ the excess.

For a finite metric space $(X,d)$ let $c_1(X,d)$ be the least $D\ge1$
such that $d/D\le\rho\le d$ for some $\ell_1$ metric $\rho$.
Write $c_1(G)=c_1(V(G),d_G)$. For a graph $G$ with at least one edge
and an integer $1\le r\le\operatorname{diam}G$, let $D_r(G)$ be the least $D\ge1$ such that a single map
$f\colon V(G)\to\ell_1$ satisfies
\[
 d_G(x,y)/D\le\|f(x)-f(y)\|_1\le d_G(x,y)
 \qquad(d_G(x,y)\le r).
\]
Thus $D_{\operatorname{diam}G}(G)=c_1(G)$. The edge bounds
imply $\|f(x)-f(y)\|_1\le d_G(x,y)$ for all pairs by the triangle
inequality. We normalize
the maximum edge length to one. The minima exist by compactness,
since the cone in~\eqref{eq:cuts} is closed and all distances are
bounded. This is the local embedding problem of Jain and
Tu~\cite[Definition~1.1]{JT} with source metric $d_G$ and constraint
graph $G^r$, in which distinct vertices are adjacent when their
distance in $G$ is at most $r$. See also~\cite[Section~5]{SS}.

Balls $B_G(x,R)=\{y:d_G(x,y)\le R\}$ carry the ambient distance.
For integral $R\ge1$ two vertices lie in a common such ball exactly
when their distance is at most $2R$, by taking a middle vertex of a
geodesic. With a common normalization the least simultaneous
distortion is therefore $D_{\min\{2R,\operatorname{diam}G\}}(G)$.

\subsection{Binary representations}
Write $\Ham$ for Hamming distance. We use the following two results
of Chepoi, Deza and Grishukhin~\cite[Corollary~2]{CDG} and
Shpectorov~\cite{Shpectorov}, respectively. See also
\cite[Corollary~1.1]{DezaLaurent}.
\begin{lemma}\label{binary}
Every $K_4$-free $\ell_1$-graph is $\ell_1$-rigid. Every $\ell_1$-rigid
graph admits a \emph{scale-two representation} by binary words satisfying
\begin{equation}\label{scale}
 \Ham(p(x),p(y))=2d(x,y).
\end{equation}
\end{lemma}
A connected cubic graph containing $K_4$ equals $K_4$. In~\eqref{scale}
each nonconstant column contributes weight $1/2$ to its cut.
Every such cut crosses an edge and hence occurs at most twice.
After deleting constant columns and translating a root to zero,
rigidity determines the words up to coordinate permutation.
They have even weight and lie in a \emph{halved cube}, whose edges
join even words at Hamming distance two and whose metric is
half the Hamming metric.

Identify words with sets of bits and use $\D$ for symmetric
difference. Label $uv$ by $p(u)\D p(v)$. The labels of a geodesic
are pairwise disjoint~\cite[Lemma~4.2(1)]{DSh}. Conversely $k$
disjoint labels give Hamming distance $2k$. Thus $uw$ starts a
geodesic from $u$ to $z$ precisely when its label lies in
$p(u)\D p(z)$, and fixing coordinates defines a convex face.
In a triangle-free graph incident labels are disjoint, since
an intersection of size one gives adjacent neighbors.

Write $C=(x_i)$ in cyclic order with subscripts modulo $|C|$.
Put $e_i=p(x_i)\D p(x_{i+1})$ and $S(C)=\bigcup_i e_i$.
On an induced cycle in a cubic graph the third edge $x_i y_i$ at
$x_i$ is its \emph{exit}, with label $f_i$ and tip $y_i$. We call
it \emph{external} or \emph{partial} according as $|f_i\cap S(C)|$
is zero or one.
\begin{lemma}[{\cite[Lemma~4.2(2)--(3)]{DSh}}]\label{cycle}
In a representation satisfying~\eqref{scale}, opposite labels on an isometric $2r$-cycle agree and the first $r$
are pairwise disjoint. On an isometric $(2r+1)$-cycle one can number
the $2r+1$ varying bits so that $e_i=\{c_{2i},c_{2i+1}\}$, with
subscripts modulo $2r+1$. The other occurrences of $c_{2i},c_{2i+1}$
are on $e_{i+r},e_{i+r+1}$, respectively.
\end{lemma}
In the odd case we have denoted the common bit of $e_i$ and
$e_{i+r}$ by $c_{2i}$. Indeed $2(i+r+1)\equiv2i+1\pmod{2r+1}$.

\subsection{Distances from a cycle}\label{sec:coords}
The slopes of the distance profile of $z$ on $C$ are
\[
 \Delta_i(z)=d(x_{i+1},z)-d(x_i,z)=1-|e_i\cap(p(x_i)\D p(z))|.
\]
At a \emph{weak minimum} $i$ we have $\Delta_{i-1}(z)\le0\le\Delta_i(z)$.
If $z$ is off an induced cycle in a cubic graph, a geodesic from such
an $x_i$ to $z$ must start with the exit. Hence
\begin{equation}\label{minimum}
 f_i\subseteq p(x_i)\D p(z).
\end{equation}
Take $p(x_0)=\varnothing$. On an isometric cycle of length $2r$
or $2r+1$ the profile of $x_0$ rises for $r$ steps and falls for
$r$ steps, with one intervening flat edge $e_r$ in the odd case.
For general $z$, the slopes on these rising and falling edges are
$1-|p(z)\cap e_i|$ and $|p(z)\cap e_i|-1$, respectively. In the
odd case $\Delta_r(z)=\mathbf1_{c_0\in p(z)}-\mathbf1_{c_{2r}\in p(z)}$.

We shall use the following observation on an isometric $(2r+1)$-cycle.
Let $T=p(z)\cap S(C)$, where $1\le |T|\le2$ and
$T\subseteq e_0\cup\cdots\cup e_{r-1}$. Let $j$ be the least
index with $T\cap e_j\ne\varnothing$.
Then $j+1$ is a weak minimum, since $\Delta_j\le0$ and
$\Delta_{j+1}\ge0$. Indeed, at most one bit can affect a later
rising edge, and $\Delta_r(z)\ge0$ since $c_{2r}\notin T$. Suppose now that $j>0$
and $p(z)\cap S(C)\subseteq e_j$. Then $0$ is also a weak minimum,
and $c_{2j}$ and $c_{2j+1}$, when present, give weak minima at
$r+j$ and $r+j+1$, respectively. Each flattens the corresponding
descending edge, whose preceding slope is nonpositive.

\begin{lemma}\label{short}
In a triangle-free graph satisfying~\eqref{scale} every shortest
odd cycle $C$ is convex. If the graph is cubic, all exits of $C$
are external when $q\ge7$, and also when $q=5$ and each vertex lies
on a unique pentagon.
\end{lemma}
\begin{proof}
Put $q=2h+1$. A shortcut would give a shorter odd closed walk,
so $C$ is isometric. Replacing an arc of length at most $h$ by
another geodesic gives an odd closed walk of length $q$, necessarily
a simple cycle by minimality. Number from the first divergence.
The edges in positions $-1,h$ are unchanged. By Lemma~\ref{cycle}
the bit of $e_h$ outside $e_{-1}$ belongs to both choices of $e_0$,
contrary to disjointness of incident labels.

The exit at $x_0$ avoids $e_{-1},e_0$, hence also $e_h$.
Each $h$-arc from $x_0$ uses all cycle bits except one bit of $e_h$.
An exit using two cycle bits would therefore start a geodesic to
$x_h$, contrary to convexity. If it uses just one, then
$d(y_0,x_{\pm h})=h$ by~\eqref{scale}. Joining $y_0$ to either
vertex by a geodesic and returning along the corresponding arc and
the exit gives another shortest odd cycle. On each such cycle the
exit is $h$ positions from the last edge of the arc. By
Lemma~\ref{cycle} its cycle bit belongs to both $e_{h-1}$ and
$e_{-h}$. These labels are disjoint for $h\ge3$, being two positions
apart. For $h=2$ the new pentagon contradicts uniqueness.
\end{proof}

\Needspace{9\baselineskip}
\section{Graphs containing triangles}\label{sec:tri}
\begin{theorem}\label{thm:triangles}
A finite connected cubic vertex-transitive $\ell_1$-graph containing a
triangle is $K_4$ or the triangular prism.
\end{theorem}

\subsection{Distances in a triangle expansion}
The \emph{triangle expansion} $G$ of a simple connected cubic graph $B$
is obtained by replacing each vertex $u$ by a triangle with vertices
(\emph{ports}) $(u,v)$, $v\sim_B u$, and matching $(u,v)$ to $(v,u)$
for each edge $uv$. Assume that $G$ admits~\eqref{scale}, with no
symmetry assumption on $B$. We can write
\[
 p((u,v))=p_u\D\{a_{u,v}\},\qquad S(u)=\{a_{u,v}:v\sim_B u\}.
\]
Indeed, the two triangle edges at any port have labels sharing just
one bit. Toggling it gives the center $p_u$, and the three port bits
are distinct.

Write $D(u,x)=p_u\D p_x$ and let $f_{uv}=f_{vu}$ label the matching
edge over $uv$. Then
\begin{equation}\label{tri:step}
 S(u)\cap S(v)=\varnothing,\qquad
 D(u,v)=\{a_{u,v},a_{v,u}\}\mathbin{\dot\cup}f_{uv},
 \qquad |D(u,v)|=4.
\end{equation}
In fact, the three-edge path across this matching edge between any
two other ports, one on each triangle, is geodesic. Two matching
edges require an intervening step, and a path with just one must
use the given edge by simplicity of $B$. Varying
the end ports, disjointness of the three labels gives~\eqref{tri:step}
and $f_{uv}\cap(S(u)\cup S(v))=\varnothing$. Also
$f_{uv}\cap f_{uw}=\varnothing$ for distinct neighbors $v,w$ of $u$.
The path from $(v,u)$ to $(w,u)$ via triangle $u$ is geodesic,
since even a route across $vw$, if present, requires a step at each end.

Fix $u,x$ at distance $d>0$ in $B$, with neighbors $v_i,w_j$,
respectively. Set $a_i=a_{u,v_i}$, $b_j=a_{x,w_j}$,
$D=D(u,x)$ and $t=t(u,x)=2d-|D|/2$. The \emph{deficit} $t$ is a
nonnegative integer by~\eqref{tri:step} along a shortest path. Put
\[
 I_i=\mathbf 1_{a_i\in D},\qquad J_j=\mathbf 1_{b_j\in D},\qquad
 \delta_{ij}=\mathbf 1_{a_i=b_j}.
\]
Let $\alpha_{ij}$ be the maximum number of the two prescriptions
\emph{start via $v_i$} and \emph{end via $w_j$} met by a single
$u$--$x$ geodesic in $B$.

\begin{lemma}[Port distances]\label{tri:ports}
If the triangle expansion $G$ of $B$ admits~\eqref{scale}, then for
$u\ne x$ we have $d_G((u,v_i),(x,w_j))=2d+1-\alpha_{ij}$,
where
\begin{equation}\label{tri:alpha}
 \alpha_{ij}=t+I_i+J_j+(1-2I_i)\delta_{ij}.
\end{equation}
If $t=0$, then
\begin{equation}\label{tri:direction}
 a_{u,v}\in D(u,x)\quad\Longleftrightarrow\quad d_B(v,x)=d_B(u,x)-1 .
\end{equation}
In this case any bit shared by $S(u),S(x)$ lies in $D$, and its
two prescriptions can be met separately but never together.
In particular $S(u)\cap S(x)=\varnothing$ if the geodesic is unique.
\end{lemma}
\begin{proof}
Lifting a geodesic requires $d$ matching edges, $d-1$ intervening steps
and one step per missed prescription. Using more matching edges
costs at least $2d+1$ steps. Comparing twice the port distance with
$|D|+2-2I_i-2J_j$ for $a_i\ne b_j$ and $|D|$ otherwise
gives~\eqref{tri:alpha}.

Let $t=0$. Pairing the first and last directions of any geodesic
gives $\alpha_{ij}=2$, hence $I_i=J_j=1$ and $a_i\ne b_j$.
If $I_i=1$ but no geodesic starts via $v_i$, every $j$ with
$J_j=1$ must have $b_j=a_i$. There is at most one such $j$, so
choose one with $J_j=0$. Neither prescription is possible, yet
\eqref{tri:alpha} gives score one. This proves~\eqref{tri:direction}
and the analogous assertion at $x$. A shared bit gives score one and
$I_i=J_j$, so both indicators equal one, as required.
\end{proof}

\Needspace{9\baselineskip}
\subsection{Distances between the centers}
\begin{lemma}\label{tri:centre}
Let $G$ be the triangle expansion of a simple connected cubic graph $B$.
If $G$ admits~\eqref{scale}, then
\begin{equation}\label{tri:exact}
 |D(u,x)|=4d_B(u,x)\qquad\hbox{for every }u,x.
\end{equation}
\end{lemma}
\begin{proof}
\emph{A minimal positive deficit.} Suppose otherwise and choose $u,x$ with $t>0$ and
$d$ least. Then $d\ge2$. On any $u$--$x$ geodesic the four-bit
sets in~\eqref{tri:step} are disjoint on every proper subpath.
Only the first and last can meet, in exactly $t$ bits. In particular
if $\alpha_{ij}=2$ and $a_i=b_j$, that bit cancels, so $I_i=J_j=0$.

For $a_i\ne b_j$, \eqref{tri:alpha} gives $t\le2$. If $t=2$, such
a pair occurs in each row and column, forcing all indicators to vanish.
No bit can be shared as it would give score three. If $t=1$ and
$I_i=1$, any $J_j=1$ would force $a_i=b_j$ and $\alpha_{ij}=2$,
contrary to cancellation. Thus all $J_j$ vanish in this case,
and $a_i=b_j$ is impossible since equal bits have equal indicators.
In either case there is a row $i$
with $J_j=0$, $a_i\ne b_j$ and $\alpha_{ij}=2$ for every $j$.
Along the corresponding geodesics each $b_j$ occurs in the last
set and cancels against $D(u,v_i)$. It lies in $D(v_i,x)$ by
disjointness on the suffix, so cannot equal $a_{v_i,u}$ by
\eqref{tri:direction}, since $u$ is farther from $x$ than $v_i$.
This puts three distinct bits in $f_{uv_i}$, a contradiction.

Interchanging $u$ and $x$ also rules out $J_j=1$ for any $j$.
Thus $t=1$, all indicators vanish and $\alpha_{ij}=1+\delta_{ij}$.
The jointly possible directions form a matching since their bits
agree. An unmatched row and column would give score zero at their
intersection, as neither direction could occur on any geodesic.
Hence the matching is perfect. Relabel so that $a_i=b_i$ for each $i$.
Only this bit cancels on a geodesic with directions $i,i$. Thus
$f_{uv_i},f_{xw_i}\subseteq D$ and $D$ avoids $S(u)=S(x)$.

\emph{Crossed directions.} For $i\ne j$, put
$\ell=d_B(v_i,w_j)$. A route via $u$ has length $d$, whereas
$\ell\le d-2$ would shorten the $u$--$x$ distance or realize $i,j$.
Thus $\ell=d-1+\varepsilon$, $\varepsilon\in\{0,1\}$.
Starting via $u$ or ending via $x$ is possible precisely when
$\ell=d$, since $d_B(u,w_j)=d_B(v_i,x)=d-1$. Doing both costs at
least $d+2$ steps. The score is therefore $\varepsilon$, giving
$d_G((v_i,u),(w_j,x))=2\ell+1-\varepsilon=2d-1+\varepsilon$.
The word difference $D\D\{a_i,a_j\}\D f_{uv_i}\D f_{xw_j}$ has
size $4d-4+2|f_{uv_i}\cap f_{xw_j}|$ since $|D|=4d-2$. Hence
$|f_{uv_i}\cap f_{xw_j}|=1+\varepsilon$. For fixed $i$ the two
sets $f_{xw_j}$, $j\ne i$, are disjoint, forcing
\begin{equation}\label{tri:cross}
 d_B(v_i,w_j)=d-1,\qquad |f_{uv_i}\cap f_{xw_j}|=1\quad(i\ne j).
\end{equation}

\emph{Descent.} Fix $i\ne j$ and the common bit $c$ in~\eqref{tri:cross}.
Consider $z$ on a $u$--$x$ geodesic starting via $v_i$ with
$k=d_B(z,x)=d_B(z,w_j)$ and $1\le k<d$. Initially take $z=v_i$ by~\eqref{tri:cross}.
Replacing the prefix or suffix by any other geodesic preserves
length $d$. Hence by the perfect matching all shortest prefixes
start via $v_i$ and all shortest suffixes end via $w_i$.

Both pairs $z,x$ and $z,w_j$ have zero deficit since $k<d$. By Lemma~\ref{tri:ports},
$S(z)$ contains neither $a_{x,w_j}$ nor $a_{w_j,x}$, since neither
direction across $xw_j$ leads closer to $z$. Also $c\notin S(z)$.
At $z=v_i$ this follows from $c\in f_{uv_i}$. For $z\ne v_i$, $c\in D(u,z)$
by disjointness on the prefix. If $c\in S(z)$, \eqref{tri:direction}
would give a geodesic to $u$ changing $c$ both on its first step
and on its last step $v_i u$, contradicting zero deficit.

Thus $|S(z)\cap D(x,w_j)|\le1$. By~\eqref{tri:direction} this
intersection is the symmetric difference of the two nonempty sets
of shortest initial directions towards $x,w_j$, identified with
their bits in $S(z)$, since $D(z,x)\D D(z,w_j)=D(x,w_j)$.
They have a common direction. For $k>1$ this step extends the chosen prefix of a
$u$--$x$ geodesic and reduces both distances to $k-1$. At $k=1$
the step would end at both $x$ and $w_j$, a contradiction.
\end{proof}

\subsection{Excluding a simple quotient}
\begin{proof}[Proof of Theorem~\ref{thm:triangles}]
Suppose $G\ne K_4$. By~\cite[Theorems~4.1 and~3.6]{PV} the triangles
partition $V(G)$ and contract to an arc-transitive cubic multigraph
$B$. The common edge multiplicity divides three. Multiplicity three
gives the triangular prism. Otherwise $B$ is simple and transitive
on turns, since each vertex stabilizer is transitive on the three
neighbors and hence on pairs. By Lemmas~\ref{binary} and~\ref{tri:centre},
$G$ admits~\eqref{scale} and every deficit is zero.

For $uv\in E(B)$ put $W_{uv}=\{z:d_B(z,u)<d_B(z,v)\}$.
By~\eqref{tri:direction} the bit $a_{u,v}$ differs from its value
at $u$ exactly on $W_{vu}$. Each bit of $D(u,v)$ is constant on
each of $W_{uv},W_{vu}$. Indeed, a geodesic from $z\in W_{uv}$
to $u$ extends across $uv$, so $D(u,z)\cap D(u,v)=\varnothing$
by~\eqref{tri:exact}, and similarly with $u,v$ interchanged.

\emph{Suppose $B$ is nonbipartite.} On a shortest odd cycle let
$x$ be opposite $pq$ and $r,s$ its neighbors towards $p,q$,
respectively. By isometry $W_{rx}$ contains $p$ but not $q$, and
$W_{sx}$ contains $q$ but not $p$. Thus $a_{x,r},a_{x,s}\in D(p,q)$.
Neither equals $a_{p,q}$ or $a_{q,p}$ by Lemma~\ref{tri:ports}, since
neither direction across $pq$ leads closer to $x$. By constancy on
the two sides of $pq$,
\[
 f_{pq}=\{a_{x,r},a_{x,s}\},\qquad
 W_{pq}\subseteq W_{rx},\quad W_{qp}\subseteq W_{sx}.
\]
The inclusions are equalities by finiteness and arc-transitivity.
Thus $W_{rx}\cap W_{sx}=\varnothing$. By transitivity on turns at
most one direction at any vertex leads closer to a given target.
All geodesics are therefore unique for their endpoints, so distinct
vertices have disjoint sets $S$ by Lemma~\ref{tri:ports}. Yet both
turns through $pq$ at $p$ occur on shortest odd cycles. Their opposite
vertices are distinct by uniqueness of geodesics, and both sets
$S$ contain $f_{pq}$, a contradiction.

\emph{Suppose $B$ is bipartite.} By transitivity on turns choose two
shortest cycles of length $2r$ using different turns through $uv$ at
$u$. Write $x_i y_i$ for the opposite edges, with $d_B(u,x_i)=r-1$.
Then $x_1\ne x_2$ by girth. On either cycle opposite labels $D$
agree, since each $r$-arc has disjoint labels by~\eqref{tri:exact}
and each bit occurs an even number of times.

Also $f_{uv}=f_{x_i y_i}$. Indeed, lift either cycle by joining the
two corresponding ports in each triangle. Antipodal ports of this
$4r$-cycle lie over opposite vertices of the $2r$-cycle. Each
prescription is possible separately but their prescribed neighbors
are themselves opposite, at distance $r$. Thus the score is one
and the port distance $2r$ by Lemma~\ref{tri:ports}. Every shorter
arc extends to such a geodesic, so the lift is isometric and
Lemma~\ref{cycle} applies.

Now $a_{u,v},a_{x_1,y_1},a_{x_2,y_2}$ lie in the two-set
$D(u,v)\setminus f_{uv}$. The centers of $u,x_1,x_2\in W_{uv}$
agree on $D(u,v)$, so no two of these bits can coincide by
Lemma~\ref{tri:ports}. This is a contradiction.
\end{proof}

\section{Squares and pentagons}\label{sec:small}
\Needspace{9\baselineskip}
\subsection{The possible signatures}
The \emph{signature} of a cubic vertex-transitive graph is the sorted
triple of numbers of shortest cycles through the edges at a vertex.

\begin{proposition}\label{smallresult}
Let $G$ be a nonbipartite cubic vertex-transitive $\ell_1$-graph.
If $g=4$, then $G$ is an odd prism. If $g=5$, then the pentagons
partition the vertices, or $G$ is the Petersen graph or the
dodecahedral graph.
\end{proposition}
\begin{proof}
By Poto\v cnik and Vidali~\cite[Theorem~1.5(2)--(3)]{PV}, apart from
signature $(0,1,1)$, the possibilities are the two stated graphs
for $g=5$ and prisms or M\"obius ladders for $g=4$. The signature
$(0,1,1)$ gives a partition into shortest cycles. For squares this
is impossible, since by convexity (Lemma~\ref{short}) a shortest odd
cycle cannot use two successive edges of a square and would therefore
alternate square and matching edges. Wang and Zhang~\cite[Theorem~4.1,
Case~1]{WZ} exclude M\"obius ladders of girth four, leaving only odd
prisms by nonbipartiteness.
\end{proof}

\subsection{Contracting the pentagons}\label{sec:pentagons}
Suppose $G$ is a cubic vertex-transitive $\ell_1$-graph of girth five
whose pentagons form a $2$-factor $F$ with complementary matching $M$.
Use~\eqref{scale} by Lemma~\ref{binary}. Contracting $F$ gives a
loopless arc-transitive $5$-regular graph $B$ of multiplicity at
most two~\cite[Theorem~3.6 and Note~3.7]{PV}. The common multiplicity
divides five, so $B$ is simple.

The matched ports $(u,v),(v,u)$ determine the edge over $uv$ with
label $f_{uv}$. Write $S(u)$ for the bits varying on pentagon $u$.
Its port order cyclically orders the neighbors of $u$ up to reversal.
The stabilizer of $u$ in the action of $\Aut(G)$ on $B$ induces
a transitive subgroup of the dihedral group of order ten. Its order
is divisible by five, so it contains all rotations. The size of a turn
is the distance between its ports, one or two.

\begin{lemma}\label{lem:pentadj}
For adjacent $u,v$ in this quotient, $S(u),S(v),f_{uv}$ are pairwise
disjoint. Joining shortest arcs in the two pentagons by the matching
edge over $uv$ always gives a geodesic.
\end{lemma}
\begin{proof}
Lemma~\ref{short} gives $f_{uv}\cap(S(u)\cup S(v))=\varnothing$.
In any triangle of $B$ all turns have the same size. Indeed, by
rotations and vertex-transitivity the group is transitive on turns of
each size, and each turn lies in at most one triangle. If a triangle
used both sizes, its orbit would cover every turn once. There are five
turns of each size per vertex, whereas each triangle in the orbit uses
them in the same ratio $1:2$ or $2:1$, a contradiction.

A bit common to both pentagons would differ from its value at the
matching ports on at least two ports of each pentagon, since its two
occurrences are nonincident by Lemma~\ref{cycle}. For every pair of
these ports, one on each side, the path across the matching edge
repeats this bit and has length $d_u+1+d_v\le5$, where $d_u,d_v$ are
the internal distances to the matching ports. A shorter path must use exactly
two matching edges via some common neighbor $w$, since one cannot
improve the length and three require at least five steps.

If the turns of $uvw$ have size one, this costs at least
$(d_u-1)+3+(d_v-1)$ by the triangle inequality, giving no improvement.
For size two the route costs at least four.
An improvement on a path of length at most five therefore leaves
no step in either end pentagon. Thus the chosen ports must be $(u,w),(v,w)$.
Fixing the first leaves at most one choice for the second, a
contradiction. Disjointness now gives geodesicity by the label test.
\end{proof}

\begin{proposition}\label{prop:penthex}
Let $G$ be a cubic vertex-transitive $\ell_1$-graph of girth five
whose pentagons partition its vertices. Contracting the pentagons
gives a triangle-free graph $B$, and $G$ contains neither a hexagon
nor a heptagon.
\end{proposition}
\begin{proof}
A hexagon or heptagon projects to a nonempty closed trail of at most
three edges, since matching edges cannot be consecutive. This would
be a triangle in $B$.

Suppose $uvw$ is a triangle with turn sizes $t_u,t_v,t_w$, where
$t_w$ is least. Between $(u,w)$ and $(v,w)$ the geodesic over $uv$ in
Lemma~\ref{lem:pentadj} has length $t_u+1+t_v$, whereas the route
via $w$ has length $2+t_w$. Hence $2t_w\le t_u+t_v\le1+t_w$. Thus all
three sizes are one. By transitivity and rotations every consecutive pair of neighbors
in port order is adjacent, and no other pair can be adjacent by the
turn sizes. Hence $B$ is locally $C_5$ and therefore
the icosahedron~\cite[Lemma~5.13]{DFPZ}. These neighbor cycles give
the spherical cyclic orders up to reversal, so $G$ is the truncated
icosahedron. By Deza and Shpectorov~\cite[Theorem~3 and the discussion
after Lemma~4.8]{DSh}, its halved-cube embedding preserving distances
up to three is unique up to cube symmetries and constant coordinates,
and fails at distance eight, contrary to~\eqref{scale}.
\end{proof}

\section{Intersections of exit labels}\label{sec:exits}
In a square-free partial cube the edges leaving a convex cycle of
length at least eight have distinct labels~\cite[Theorem~3.1]{Wang}.
At scale two distinct labels may still meet.

Let $G$ be cubic and satisfy~\eqref{scale}. For an induced cycle
$C=(x_i)$ with external exits put $p_C(z)=p(z)\D p(x_0)$ and
\[
 X_i=p_C(x_i),\qquad P_C(z)=p_C(z)\cap S(C),\qquad
 B_C(z)=p_C(z)\setminus S(C).
\]
The \emph{outside support} $B_C(z)$ is independent of the origin
on $C$. A set $T$ of outside bits \emph{permits} the exits in
$A(T)=\{i:f_i\subseteq T\}$. Those in $A_C(z)=A(B_C(z))$ are
\emph{available} at $z$. For $z$ off $C$, every weak minimum belongs
to $A_C(z)$ by~\eqref{minimum}. Thus $|B_C(z)|\ge2$.

In girth at least six adjacent exits of any induced cycle have
disjoint labels, even for partial exits. Indeed $f_i,f_{i+1}$ avoid
$e_i$, so if they meet their tips are at distance one or two.
A geodesic between the tips avoids both bases by triangle-freeness,
giving a square or pentagon with the exits and $e_i$. This argument
also applies to the pentagons of Section~\ref{sec:pentagons}, since a
second pentagon through a base is excluded.

In the next two lemmas the exits are external and adjacent exit
labels are disjoint. Suppose two labels meet and let $T$ be their
union. Since $|T|\le3$, $A(T)$ has no consecutive indices. Any two labels permitted by $T$ meet.
A geodesic between their tips retains a common outside bit and uses
no outside bits beyond $T$. It thus stays off $C$, and all weak
minima along it belong to $A(T)$.

\begin{lemma}\label{oddinter}
In a triangle-free cubic graph satisfying~\eqref{scale}, let $C$
be an isometric $(2r+1)$-cycle, $r\ge2$, with external exits and
adjacent exit labels disjoint. The exit labels are distinct.
Any two meeting labels belong to a triple $\{a,b\},\{b,c\},\{a,c\}$
of exit labels with cyclic gaps $2,2,3$ for $r=3$ or $3,3,3$ for
$r=4$, up to order. No other $r$ occurs.
\end{lemma}
\begin{proof}
Number the ends of a gap in $A(T)$ as $0,s$ with $2\le s\le r$,
initially taking a shortest gap. On a geodesic from $y_0$ to $y_s$
the only cycle bits that change are in $e_0,\ldots,e_{s-1}$.
If $f_0=f_s$, every outside bit is fixed. Otherwise a first step
using only outside bits would replace $f_0$ by $f_s$ at fixed
projection, giving a second exit at $x_0$ by~\eqref{scale}. Thus
the first step changes a cycle bit. By Section~\ref{sec:coords} the least index $j$ touched gives a
weak minimum at $j+1$. The gap forces $j=s-1$. Changing both bits
of $e_{s-1}$ would give consecutive weak minima at $r+s-1,r+s$.
Hence the step changes just one bit
of $e_{s-1}$ and adds a bit of $T\setminus f_0$, since removing an
outside bit would leave a singleton outside support. This proves
$|T|=3$, ruling out equal labels by applying the argument to their
two-bit union and a shortest gap.

The changed bit gives a weak minimum at
$t\in\{r+s-1,r+s\}$. Thus $0,s,t\in A(T)$,
and these exhaust $A(T)$ since $T$ has just three two-subsets. All three gaps are at most $r$ as $s\ge2$.
Apply the same argument in each direction across each gap. At any
tip the two first steps add the same extra bit of $T$ and so coincide
by disjointness of incident labels. If the gaps in order are
$a',b',c'$, the common cycle bit at the first tip belongs to
$e_{a'-1}\cap e_{a'+b'}$. Thus $b'+1\in\{r,r+1\}$ by Lemma~\ref{cycle}.
Each gap is therefore $r-1$ or $r$ and at least two.
Thus $6\le2r+1$ and $3(r-1)\le2r+1$, giving $r=3$ or $4$
and the stated gaps.
\end{proof}

\begin{lemma}\label{eveninter}
Let $G$ be a cubic graph of girth at least six satisfying~\eqref{scale}
and $C$ an isometric $2r$-cycle, $r\ge4$, with external exits.
If two exit labels meet, $r$ is odd, their positions have the same
parity and all positions of that parity have the same label.
No intersection occurs in girth at least seven.
\end{lemma}
\begin{proof}
We adapt the gap argument of~\cite[Theorem~3.1]{Wang}. Number any
two members of $A(T)$ as $0,s$ with $2\le s\le r$. For $0<j<s$
a geodesic between their tips changes all four bits of
$e_{j-1}\cup e_j$. Let $u,v$ count the changes in these pairs at
the first step affecting either. Then $1\le u+v\le2$. Immediately
afterwards the slopes around $j$ are $1-u,1-v$ and those around
$j+r$ are $u-1,v-1$. Thus $j$ is a weak minimum if $u\ge1,v\le1$,
and $j+r$ if $u\le1,v\ge1$. At least one holds.

If $0,s$ bound a gap, the $s-1$ opposite interior indices must
all lie in $A(T)$, forcing $s=2$. Choosing a shortest gap thus gives
$0,2,r+1\in A(T)$. The intervening arcs have lengths $2,r-1,r-1$,
so every gap is at most $r$ and hence equals two. Thus $A(T)$
consists of the even indices and $r$ is odd since $r+1\in A(T)$.
Among these $r\ge5$ labels at most three are distinct. Applying
the argument to the two-bit union of two equal labels forces equality
throughout the parity class. Equal exits two apart give tips at
distance two whose geodesic retains both outside bits, yielding a
hexagon.
\end{proof}

\Needspace{9\baselineskip}
\section{A girth bound without transitivity}\label{sec:large}
To prove Theorem~\ref{largebound} we extend a path until both
forward choices force cycles.

\subsection{Extending a clean path}\label{sec:paths}
The face on $L$ through $v$ consists of the vertices agreeing with
$v$ outside $L$. A path is \emph{clean} if its labels are pairwise
disjoint and every other edge incident with the path avoids all
these labels. Its subpaths are clean. The path fills the face on
its bits, since the face is connected and no edge in it leaves the
path. Hence the path is a unique geodesic.

The following extension of~\cite[Lemmas~2.1--2.2]{Wang} to scale
two allows an intersection in just one bit, producing an odd cycle.
\begin{lemma}\label{extend}
Let $G$ be a cubic graph of girth at least six satisfying~\eqref{scale}.
Suppose a nonbacktracking extension of a clean path by an edge
labeled $f$ is not clean. Then at some earlier vertex an off-path
label meets $f$. Denote the suffix of the original path from the
last such vertex by $x_0,\ldots,x_s$, and one such label at $x_0$
by $b$. There is a convex cycle $C$ containing this suffix with
edges $b,f$ immediately before and after it. Its length is $2s+2$
if $b=f$ and $2s+3$ otherwise. It fills the face on its bits.
\end{lemma}
\begin{proof}
By cleanness $f$ avoids all path labels, so the extension is
geodesic. If no earlier off-path label meets $f$, some edge at
the new tip, with label $k\ne f$, must meet an old label.
Let $u$ immediately precede such a label, $L$ be the union of
labels on the extended suffix from $u$, and $v$ the other end of
the $k$-edge. Then $u\ne v$ since the suffix is geodesic of length
at least two. Now $p(u)\D p(v)=L\D k$ omits a bit of the first
suffix label and contains at most one bit outside $L$. All other
labels at $u$ avoid $L$ by cleanness and our supposition, leaving
no first step of a geodesic to $v$.

Choose $x_0,b$ as stated. Incident labels are disjoint, so $s\ge1$.
Take $p(x_0)=\varnothing$ and put $A=\bigcup_{i=0}^{s-1}e_i$,
where $e_i$ labels $x_ix_{i+1}$. The suffix fills the face on $A$.
In the face on $A\cup b\cup f$ only $b,f$ leave the suffix.
Indeed all outgoing labels avoid $A$. At interior vertices they
also avoid $f$ by the choice of $x_0$, leaving at most one bit in
$b\setminus f$. At $x_0$ and $x_s$ any further label avoids $b$
and $f$, respectively, again leaving at most one bit.

Write a vertex of this face outside the suffix as $(U,H)$, with
$U\subseteq A$ and $H\subseteq b\cup f$. A geodesic to the suffix
enters via $b$ or $f$, so $H$ contains at least one of them.
If $b\subseteq H$ but $f\not\subseteq H$, a geodesic to $x_s$
passes through $x_0$, forcing $U=\varnothing$ and then $H=b$ by
parity. The reverse case gives $(A,f)$. Otherwise $H=b\cup f$. For each $A_j=p(x_j)$, entry from the left
or right on a geodesic to $x_j$ gives, respectively,
\[
 U\cap A_j=\varnothing\qquad\text{or}\qquad A\setminus A_j\subseteq U.
\]
Indeed, after entry at $x_0$ the arc to $x_j$ changes every bit
of $A_j$, so none can have changed on the way to $x_0$.
Entry at $x_s$ gives the other alternative.
Taking $j$ just after the first pair met by $U\ne\varnothing$
shows that $U$ consists of a suffix of pairs, possibly missing
one bit of its first pair.

A geodesic between the tips $(\varnothing,b),(A,f)$ retains
$b\cap f$, hence avoids the suffix. If $b=f$, every $U$ has
even size and consists of whole pairs. The geodesic has length
$s$ and visits the unique word at each even size from $0$ to
$2s$, exhausting the face outside the suffix.

If $b\ne f$, all vertices off the suffix except the two tips
have $H=b\cup f$ and $|U|$ odd. Along the geodesic of length $s+1$
the set $U$ grows by inclusion. The first step adds
the bit of $f\setminus b$ and its last drops the bit of $b\setminus f$.
Each adds one bit of $A$, and each intermediate step adds two.
Thus the levels $|U|=1,3,\ldots,2s-1$ occur in order. Each admits
at most two words, differing in two bits and hence adjacent if
both occur. Every such word has
a neighbor at the preceding level, starting with the left tip.
Indeed a geodesic to that tip retains $b$, avoiding both the suffix
and the right tip. Until its last step the part $H=b\cup f$ is
therefore fixed, so each step drops two bits of $U$. Inductively each level has just one vertex, since two would
form a triangle with their common predecessor.

Thus the two geodesics exhaust the face. Both are chordless and
only $b,f$ join them, giving the required convex cycle with
varying bits $A\cup b\cup f$.
\end{proof}

\Needspace{9\baselineskip}
\subsection{Partial exits}
\begin{lemma}\label{partial}
Under the hypotheses of Lemma~\ref{extend}, let $C$ be the cycle
obtained there. All its exits are external if $C$ is even or
$q\ge9$. On an odd $C$ all partial exits, if any, use the same
outside bit.
\end{lemma}
\begin{proof}
Since $C$ fills its face, no exit uses two cycle bits.
Number temporarily from a partial exit using outside bit $t$.
On a $(2r+1)$-cycle its cycle bit occurs on
\[
 e_k,\quad e_{k+r+\varepsilon},\qquad
 \varepsilon\in\{0,1\},\quad 1\le k\le r-1-\varepsilon.
\]
Indeed it avoids both incident labels, hence also $e_r$ by
Lemma~\ref{cycle}, and occurs once on each of the rising and
descending arcs. For length $2r$ take $\varepsilon=0$ and
$1\le k\le r-2$. For $y_0$ the slopes at the two occurrences become zero,
making $k+1,k+r+\varepsilon$ weak minima. By~\eqref{minimum}
both exits are partial and use $t$, the only outside bit of $y_0$.
Call these positions \emph{forced} from $0$. Together with $0$
they give gaps $k+1,r-1+\varepsilon,r+1-k-\varepsilon$ in the odd
case, all at most $r$, and $k+1,r-1,r-k$ in the even case, all
less than $r$.
The forced positions are at cyclic distance at least three from $0$.
Indeed, at distance two the arc from $0$ uses the touched bit, giving distance
two to $y_0$. The exit there must start a geodesic to $y_0$, making the
tips adjacent and giving a pentagon.

Restore the indexing of Lemma~\ref{extend}, with $s=r-1$,
$b=e_{-1}$ and $f=e_{r-1}$. By the gap bound, a partial exit
using $t$ occurs in every run of $r$ vertices, in particular
among $x_0,\ldots,x_{r-1}$, for every such $t$.
Cleanness excludes the path labels there. In the even case
incidence or the choice of $x_0$ also excludes $b=f$, a contradiction.

In the odd case Lemma~\ref{cycle} gives
\[
 b=e_{2r}=\{c_{2r-1},c_{2r}\},\qquad
 f=e_{r-1}=\{c_{2r-2},c_{2r-1}\}.
\]
At $x_0$ only $c_{2r-2}$ is possible, forcing $x_{2r-1}$ by its
occurrence on $e_{2r-1}$. At $x_{r-1}$ only $c_{2r}$ is possible,
forcing $x_{r+1}$ by its occurrence on $e_r$. Both give the
excluded distance two. At $x_i$, $1\le i\le r-2$, the exit avoids
$f$ by the choice of $x_0$. Only $c_{2r}$ remains, occurring on
$e_r,e_{2r}$ at offsets $r-i,2r-i$. This forces $x_{r+1}$ and
$x_{2r}$. Thus every such $t$ occurs in the partial exit at
$x_{2r}$, which has only one outside bit.

Suppose $q\ge9$ and a partial exit exists. Among all partial exits
on $C$ minimize the cyclic distance $d$ to either forced position.
Renumber and orient so that these vertices are $x_0,x_d$, $d\le r$.
The touched bit lies on $e_{d-1}$, since for the second position
$k+r+\varepsilon$ reversal gives $d=r+1-k-\varepsilon$ and sends
its outgoing edge to $e_{d-1}$. Thus $d(y_0,x_d)=d$, giving an odd
closed walk of length $2d+1$ through $x_0$, so $d\ge4$.

With $p(x_0)=\varnothing$, a geodesic from $y_0$ to $x_d$ uses only
$t$ and $e_0,\ldots,e_{d-1}$. Only $x_0,\ldots,x_d$ of $C$ lie in
this face. Indeed $x_{d+1},\ldots,x_r$, if present, use $e_d$,
and $x_{r+1},\ldots,x_{2r}$ retain $c_{2r}$ on the reverse arc.
The touched bit is present at both $y_0$ and $x_d$ and hence
throughout the geodesic. This excludes $x_0$. For $0<j<d$ neither
first entry at $x_j$ nor a weak minimum at $j$ for an off-cycle
vertex of the geodesic is possible. Either would force the exit at
$x_j$ to use $t$ and a bit of some $e_a$, $0\le a<d$, by the face
restriction and~\eqref{minimum}. Incidence excludes $a=j-1,j$.
Orient the arc from $x_j$ towards $e_a$. This edge lies on the
rising arc, so its far end is a forced position. Its distance from
$x_j$ is $a-j+1$ if $a>j$ and $j-a$ if $a<j-1$. Both are less
than $d$, contrary to its choice.

Thus entry occurs at $x_d$, and $t$ persists until then since
$C$ fills its face. At each vertex $z$ before entry put
$m_i=|p(z)\cap e_i|$, $0\le i<d$. Since the slope at $i$ is $1-m_i$, the
absence of interior weak minima gives $m_{i-1}\ge1\Rightarrow m_i=2$ for $1\le i<d$.
The sum $\sum_i m_i=|p(z)|-1$ is odd since $t$ is present.
Thus the counts are zeros followed by a single one and then twos. The first three vertices precede entry
as $d\ge4$. Each step between them adds two bits, so their singleton
indices are $d-1,d-2,d-3$. For $l=d-2,d-3$ the preceding pair is
empty and the following one full. Hence the descending labels
\[
 e_{r+l}=\{c_{2l-1},c_{2l}\},\qquad
 e_{r+l+1}=\{c_{2l+1},c_{2l+2}\}
\]
meet $p(z)$ in at most one and at least one bit, respectively.
Since $1\le l\le r-2$, both slopes were originally $-1$. They are now
nonpositive and nonnegative, respectively, giving a weak minimum
at $r+l+1$. The two vertices have the same sole outside bit $t$,
so~\eqref{minimum} forces $t$ in the consecutive exits at
$x_{r+d-1},x_{r+d-2}$, contrary to Section~\ref{sec:exits}.
\end{proof}

\subsection{Two nine-cycles with a common path}
\begin{proof}[Proof of Theorem~\ref{largebound}]
Suppose $g\ge8$. Then $q\ge9$, allowing $q=\infty$, and
Lemma~\ref{binary} applies. Take a longest clean path as
in~\cite[Proposition~4.1]{Wang}, of length $n\ge1$ since every
edge is clean. Both forward extensions fail to be clean.
Lemma~\ref{extend} gives suffix lengths $s\ge s'\ge3$ by girth.
Let $C$ be the cycle for $s$, with notation $x_0,\ldots,x_s,b,f$
as in that lemma. The other extension is an exit of $C$ meeting
an off-path label at $x_j$, $j=s-s'$. This label also belongs to
an exit. For $j>0$ both path edges at $x_j$ lie on $C$, and for
$j=0$ the other extension is external by Lemma~\ref{partial} and
cannot meet $b$.

Lemma~\ref{partial} gives external exits, so Lemmas~\ref{eveninter}
and~\ref{oddinter} leave only a nine-cycle. Hence $s=s'=3$ and
$j=0$. The two meeting exits are distinct by Lemma~\ref{oddinter},
so the second cycle also has length nine. The cycles use different
edges at each end of the shared three-edge path. Both edges
preceding it at $x_0$ are off the original path by construction,
impossible at an internal vertex. Thus $n=3$.

Every nonbacktracking three-edge path is clean, since a first
failure would give a cycle of length at most seven by
Lemma~\ref{extend}. Hence each such path is longest among clean
paths. We have $q=9$. On \emph{any} nine-cycle $C$ extend
$x_i,\ldots,x_{i+3}$ by the exit at $x_{i+3}$. The suffix in
Lemma~\ref{extend} must have length at least three, so $f_{i+3}$
meets a label at $x_i$. Externality by Lemma~\ref{short} excludes
$e_{i-1}$. Thus $f_i,f_{i+3}$ meet and are distinct by
Lemma~\ref{oddinter}, giving a second nine-cycle on this arc
using both exits.

By Lemma~\ref{oddinter} the exit labels on $C$ intersect exactly
within residue classes modulo three. Each class uses all pairs
of a three-set, and these three-sets are disjoint. Consider the
alternative cycles on the arcs from $x_0$ to $x_3$ and $x_{-3}$.
Both pass through $y_0$ and are shortest odd cycles since $q=9$.
On each, number from $x_0$ towards the far end of the arc. The edge
from $y_0$ away from $x_0$ and the exit at the far end have positions
$-2$ and $3$. They are four positions apart cyclically and share
a bit by Lemma~\ref{cycle}. Since the former avoids
$f_0$, this is the unique bit of class zero outside $f_0$.
By disjointness of incident labels the two cycles therefore use
the same edge at $y_0$ to continue away from $x_0$.

Let $R$ label the remaining edge at $y_0$. In the two alternative
cycles $y_0$ is three steps from $x_2,x_{-2}$, respectively.
These vertices retain their exits $f_2,f_{-2}$ as they are internal
to the shared arcs. The distance-three conclusion applied to the
two alternative cycles shows that $R$ meets both labels, taking
one bit from each since their classes differ.

For the other end $w$ of the $R$-edge, $p(w)=f_0\cup R$ relative
to $x_0$. A geodesic from $w$ to $y_2$ retains the common bit of
$R,f_2$, hence stays off $C$. Its outside support lies in
$f_0\cup R\cup f_2$, permitting only exits $0,2$ since the union
contains just $f_0,f_2$ from classes zero and two and one bit
from class one. The first step changing cycle bits touches only
$e_0,e_1$. By Section~\ref{sec:coords} a change in $e_0$ gives a
weak minimum at $1$, and a change confined to $e_1$ on the cycle
gives one at $5$ or $6$. Both contradict~\eqref{minimum}.
\end{proof}

\section{Vertex-transitive graphs of girth six or seven}\label{sec:middle}
The incidence count in~\cite[Lemmas~3.1(3) and 3.2]{PV} extends to
invariant families of odd cycles.
\begin{lemma}\label{turn}
For a nonempty automorphism-invariant family of odd cycles in a
cubic vertex-transitive graph, either its cycles partition the vertices
or every turn occurs in the family.
\end{lemma}
\begin{proof}
Each vertex lies on the same number $m>0$ of cycles of the family
and has the same number of turns in them. One turn forces unique
continuation in both directions, giving a partition. With two turns,
their common edge lies on all $m$ cycles, which also exhaust the
cycles through its other end. Thus the common edges form a perfect
matching. Every cycle of the family would alternate matching and
other edges, contradicting oddness.
\end{proof}

\subsection{Hexagons and shortest odd cycles}\label{sec:six}
In a partial cube of girth six, a hexagon and a convex cycle of
length at least eight share at most an edge~\cite[Corollary~3.3, p.~8]{HXX}.
At scale two we also need odd cycles with partial exits.
\begin{lemma}\label{hexhit}
Let $C$ be a convex cycle of length at least seven in a cubic graph of
girth six satisfying~\eqref{scale}. Suppose all exits are external,
or $C$ is an odd cycle supplied by Lemma~\ref{extend}.
If $x_0x_1x_2$ lies on a hexagon then $f_0=f_2$. If $C$ is odd, no such hexagon can occur.
\end{lemma}
\begin{proof}
Every hexagon is isometric by girth. It cannot continue on $C$
at either end of $x_0x_1x_2$, since the complementary three-edge
geodesic would violate convexity of the longer induced cycle.
Hence $f_0=f_2=U$ by opposite labels. Suppose $|C|=2r+1$.
By incidence $U$ avoids $e_{-1},e_0,e_1,e_2$ and hence, by
Lemma~\ref{cycle}, also
\[
 e_r=\{c_{2r},c_0\},\quad e_{r+1}=\{c_1,c_2\},\quad
 e_{r+2}=\{c_3,c_4\}.
\]
Each exit has an outside bit by assumption or Lemma~\ref{extend}.
Write the hexagon as $x_0,x_1,x_2,y_2,z,y_0$. Its successive labels
are $e_0,e_1,U,e_0,e_1,U$. Thus $z$ has word $U\cup e_1$ relative
to $x_0$ and lies off $C$. Its slopes
on these three edges vanish, as $e_r$ was flat and the two
descending edges each contain one bit of $e_1$. Thus $r+1,r+2$
are weak minima, forcing both exits to use outside bits of $U$.
They intersect if $U$ has only one outside bit or if either exit
is external. If both exits are partial, Lemma~\ref{partial} gives
a common outside bit. All cases contradict adjacent disjointness.
\end{proof}

\begin{proposition}\label{six}
No nonbipartite cubic vertex-transitive $\ell_1$-graph has girth six.
\end{proposition}
\begin{proof}
Suppose otherwise and apply Lemma~\ref{binary}. By transitivity
each vertex lies on a hexagon and on a shortest odd cycle.
By Lemmas~\ref{short} and~\ref{hexhit} these cycles cannot share
a turn. Hence by Lemma~\ref{turn} the shortest odd cycles partition
the vertices into fibers of size $q=2h+1$. Denote their edges by
$F$ and the complementary perfect matching by $M$.

Hexagons alternate $F,M$ since consecutive $F$ edges are forbidden.
The stabilizer of a fiber acts transitively on it. Its induced
group has order divisible by $q$ and its rotation subgroup has
index at most two. As $q$ is odd this gives all rotations.
Thus the $F$ edges are equivalent and each lies on a hexagon
with both incident matching edges. In particular every mixed turn
(one edge of $F$ and one of $M$) lies on a hexagon.

Construct a nonbacktracking walk repeating $M,F,F$. After $uv\in F$
and $vw\in M$ choose an $F$ edge at $w$ as follows. A hexagon
through $uv,vw$ must contain the matching edge at $u$. The edge opposite this matching
edge is the next $F$ edge at $w$, with the same label. Since the
two $F$ labels at $w$ are disjoint, at most one choice is forbidden.
The other three-edge segments, of types $M,F,F$ and $F,F,M$,
cannot lie on a hexagon. Thus the walk continues indefinitely without
three successive steps on a hexagon.

Since clean paths are geodesic, finiteness gives a first prefix
which is not clean. Its last label avoids all earlier ones by
cleanness of the shorter prefix, so it is still geodesic.
The cycle $C$ of Lemma~\ref{extend} contains the last $s+1$
steps. A hexagon would have $s+1=3$, already excluded. Hence
$|C|\ge7$ and $s+1\ge3$, so $C$ contains a matching edge
$x_ix_{i+1}$. Both adjacent turns are mixed and lie on hexagons.
If $C$ is even, its exits are external by Lemma~\ref{partial}.
Thus Lemma~\ref{hexhit} applies in either case. It excludes odd $C$
and gives
$f_{i-1}=f_{i+1}$ and $f_i=f_{i+2}$.
Thus both parity classes have a repeated exit label. By
Lemmas~\ref{partial} and~\ref{eveninter} the exit labels are
constant on each class. Equal exits two apart give a
hexagon, so every turn on $C$ lies on one. This excludes $F,F$
and forces $C$ to alternate $F,M$. A hexagon through an $F$ edge of $C$ must use the
matching edges at both ends. It therefore shares three consecutive
edges with $C$. The complementary three-edge geodesic cannot lie on the induced cycle $C$ of length
at least eight, contradicting convexity.
\end{proof}

\Needspace{9\baselineskip}
\subsection{Heptagons and their shared turns}\label{sec:seven}
We derive the signatures $(0,1,1)$ and $(2,2,2)$ directly from
the metric, independently of the list in~\cite[Theorem~1]{LT}.
\begin{proposition}\label{seven}
Let $G$ be a cubic vertex-transitive graph of girth seven satisfying
\eqref{scale}. Its heptagons either partition the vertices or cover
every turn exactly once. In either case, on each heptagon the exit
labels are external and pairwise disjoint.
\end{proposition}
\begin{proof}
Fix a heptagon $C$. Its exits are external by Lemma~\ref{short}.
Two heptagons cannot share three consecutive edges. At the first
divergence thereafter the exit must meet the first of the last
three labels by Lemma~\ref{cycle}, contradicting externality.
Thus at most two heptagons contain any turn, since there are just
two continuations at one end.

Mark the middle vertex of a turn on $C$ shared by two heptagons.
We claim $x_{i+1}$ is marked if and only if $f_i,f_{i+2}$ meet.
Externality gives
\[
  2d(y_i,y_{i+2})=4+|f_i\D f_{i+2}|.
\]
A second heptagon must use both exits and join their tips by a
three-edge geodesic, proving necessity. Conversely, meeting labels
share just one bit by Lemma~\ref{oddinter}. A geodesic between
the tips then has length three and retains this outside bit, so
avoids $C$ and completes a second heptagon.

By Lemma~\ref{oddinter} each mark comes from a triple of positions
with gaps $2,2,3$, giving two marks. Each meeting pair determines
its triple since the third label is forced and all labels are
distinct. We show that triples are disjoint. Up to symmetry write
\[
 f_0=\{a,b\},\quad f_2=\{b,c\},\quad f_4=\{a,c\}.
\]
Every position in a triple has a partner at distance two.
Position $2$ already has both partners. Since the pair $0,2$
determines its triple, a second triple through $0$ must use $0,5$, and $f_5$ must contain $b$ and avoid $a,c$ by disjointness
from $f_4$. The triple through $0,5$ would need a label containing
$a$ at $2$ or $3$, impossible by the displayed labels and
disjointness of $f_3,f_4$. Reflection treats $4$. Thus $C$ has
zero, two or four marks.

By Lemma~\ref{turn} the heptagons partition the vertices or cover
every turn. In the latter case let $b$ count the turns covered
twice at a vertex, constant by transitivity. Each vertex lies on
$3+b$ heptagons with $2b$ marked incidences. For $n=|V(G)|$
this gives $n(3+b)/7$ heptagons and $2nb$ marked incidences. The mean
number of marks per heptagon satisfies $14b/(3+b)\le4$, so $b\le1$. If $b=1$, the incident edges lie on
$3,3,2$ heptagons. Each unmarked turn uses exactly one edge of
count two and each marked turn none. Counting both ends of these
edges on $C$ gives an even number of unmarked turns, impossible
since $C$ has odd length and an even number of marks. Thus $b=0$.
In either surviving case there are no marks, so Lemma~\ref{oddinter}
excludes all intersections.
\end{proof}

\section{Minimal outside supports on odd cycles}\label{sec:layers}
Let $C$ be an isometric $(2h+1)$-cycle, $h\ge2$, with pairwise
disjoint external exits in a cubic graph satisfying~\eqref{scale}.
Use the notation of Section~\ref{sec:exits}, writing a word as
$(P_C(z),B_C(z))$. A set is \emph{realized} if it equals $B_C(z)$
for some $z$. When renumbering $C$ we translate the new origin
to zero. This preserves labels and outside supports.

If $A_C(z)=\{i\}$, then
\begin{equation}\label{sole}
 P_C(z)=X_i .
\end{equation}
Indeed, $i$ is the only weak minimum by~\eqref{minimum}. The profile
must rise strictly from $i$. Elsewhere a nonpositive slope must be
followed by a negative one. Thus there is a strict rise, at most one
flat edge at the maximum and a strict fall. The slopes sum to zero,
so both strict parts have length $h$. Along either $h$-arc from
$x_i$, each step increases distance to $z$. Hence $z$ agrees with
$x_i$ on the bits of both arcs, which exhaust $S(C)$.

\begin{lemma}\label{layers}
For $C$ as above, let $B$ be inclusion-minimal among realized sets
with $|A(B)|\ge2$. Then $A(B)$ consists of two adjacent indices, say
$0,1$. From $x_i$, $i=0,1$, there is a geodesic $P_i$ of length
$k=\lfloor |B|/2\rfloor$ using only bits of $B$. Let $U_i(l)$ be its
outside support after $l$ steps.
\begin{enumerate}
\item If $|B|=2k$, the ends are adjacent with outside support $B$,
and $U_1(k-l)=B\setminus U_0(l)$ for $0\le l\le k$.
\item If $|B|=2k+1$, the ends have a common neighbor with outside
support $B$, and
\[
 U_0(l)\cap U_1(k-l)=\varnothing\quad(0\le l\le k),\qquad
 |U_0(l)\cap U_1(k+1-l)|=1\quad(1\le l\le k).
\]
\end{enumerate}
The two paths, the indicated connection and $x_0x_1$ form a cycle
of length $2k+2$ or $2k+3$, respectively.
\end{lemma}
\begin{proof}
Disjointness gives $|B|\ge4$. Each nonempty proper realized subset
of $B$ permits just one exit by minimality and~\eqref{minimum}.
It therefore determines the projection by~\eqref{sole} and has even
size by~\eqref{scale}.

Fix $z$ realizing $B$. For each $i\in A(B)$ a geodesic from $x_i$
to $z$ can start with the exit, since $f_i\subseteq B$. Its outside
support grows by inclusion. Until first reaching $B$, it retains
$f_i$ after the initial step and hence has projection $X_i$.
Each step strictly before entry therefore adds two outside bits.
The size just before entry is even. The entering step must add
one or two outside bits, hence two if $|B|$ is even and one otherwise. Let $P_i$ consist of
the first $k$ steps, including the entering step only in the even case.

For $i\ne j$ a geodesic between levels $l,t$ of $P_i,P_j$ has length
\[
 d_C(x_i,x_j)+l+t-|U_i(l)\cap U_j(t)|
\]
and keeps its outside supports in $B$, since coordinates equal at
both ends stay fixed. It must visit $\varnothing$ or $B$ as outside
support. Indeed, the endpoint projections $X_i,X_j$ differ,
whereas the projection cannot change in a step between nonempty
proper supports. Equal supports determine it, and distinct ones of
even size require both bits to change outside $C$.

\caseof{Even case.}
Every step uses two outside or two cycle bits. For $t=k-l$ either
visit requires at least $k$ outside steps, in addition to at least
$d_C(x_i,x_j)$ cycle steps. The length formula forces
$U_i(l),U_j(k-l)$ to be disjoint and hence complementary. A third
index $\nu$ would give
$f_i=U_i(1)=B\setminus U_\nu(k-1)=U_j(1)=f_j$.

Write $A(B)=\{0,s\}$, $1\le s\le h$. If $s\ge2$, the first step
from $(X_0,B)$ towards $(X_s,B)$ changes two bits in
$e_0,\ldots,e_{s-1}$. By the slope calculation in
Section~\ref{sec:coords}, the least index $j$ touched gives a weak
minimum at $j+1$, so $j=s-1$. Both bits of $e_{s-1}$ change, forcing
weak minima at $h+s-1,h+s$, outside $A(B)$. Thus $s=1$, and the
terminal words are adjacent.

\caseof{Odd case.}
The entering step adds one outside bit and changes one cycle bit.
All other exits permitted by $B$ must use the added bit, so there
is just one other exit. Number from $i=0$, orienting $C$ so that
the changed cycle bit lies on $e_l$, $0\le l<h$. This is possible
since the two $h$-arcs from $x_0$ cover $S(C)$. If $l\ge1$,
Section~\ref{sec:coords} gives weak minima at $0,l+1$ and one of
$h+l,h+l+1$, impossible. On $e_0$, changing $c_1$ gives minima
$0,1,h+1$, whereas $c_0$ gives just $0,1$. Thus $A(B)=\{0,1\}$.
From either base the changed bit is on the base edge and the edge
opposite that base. The first entries therefore coincide, since
$X_0\D\{c_0\}=X_1\D\{c_1\}$, whether or not this entry is $z$.

If $U_0(l),U_1(t)$ intersect, a common bit persists. The geodesic
considered above must then visit $B$. Counting missing outside bits
on either side of that visit gives
\[
 1+l+t-|U_0(l)\cap U_1(t)|
 \ge \left\lceil\frac{2k+1-2l}{2}\right\rceil+
     \left\lceil\frac{2k+1-2t}{2}\right\rceil
 =2k+2-l-t .
\]
For $l+t=k$ this excludes intersection. For $l+t=k+1$ the sizes
sum to $2k+2>|B|$, so the intersection has exactly one bit.
In both cases the paths have distinct constant projections, giving
the asserted simple cycles.
\end{proof}

\begin{corollary}\label{avoid}
Under the hypotheses on $C$ in Lemma~\ref{layers}, if
$A_C(z)=\{i\}$ then $B_C(z)\cap f_j=\varnothing$ whenever $i,j$
have cyclic distance at least two.
\end{corollary}
\begin{proof}
Otherwise a geodesic from $z$ to $y_j$ retains a common outside bit.
Its supports lie in $B_C(z)\cup f_j$, permitting only $i,j$ by
disjointness. If these are never available together, the projection
must pass in one step from $X_i$ to $X_j$ by~\eqref{sole}, changing
at least four bits. But a minimal realized subset permitting both
contradicts Lemma~\ref{layers}.
\end{proof}

\section{Unique geodesics and the classification}\label{sec:final}
\subsection{Two configurations}\label{sec:config}
In a finite cubic graph satisfying~\eqref{scale} consider the
following two cases and the walks associated with them.

\caseof{(I)}
We have $g=q\in\{5,7\}$, and the shortest cycles partition the
vertices into fibers with complementary matching $M$. For $g=5$
the quotient is simple and triangle-free and there are no hexagons
or heptagons, as in Proposition~\ref{prop:penthex}.
Take a matching edge, then two successive edges in either direction
around the new fiber, and repeat.

\caseof{(II)}
The girth is seven and every turn lies on exactly one heptagon.
Start with any two consecutive nonbacktracking steps. Thereafter
take the exit from the unique heptagon containing the last two edges.

A \emph{legal walk} is a finite initial segment of either walk
containing at least one edge. In both
cases the shortest odd cycles have external exits by Lemma~\ref{short}.
Adjacent exit labels are disjoint by Section~\ref{sec:exits}.
For pentagons this excludes all intersections by Lemma~\ref{oddinter}.
On a heptagon an intersection would give a pair at distance two
by the same lemma, hence a shared turn by the marking argument of
Proposition~\ref{seven}. This local argument needs no transitivity.
Thus Section~\ref{sec:layers} applies in both cases.

For a legal walk starting at $y_0$, let $D=(y_i)$ be the shortest
odd cycle through the other two edges at $y_0$. This is the initial
fiber in (I). We use $y_i$ here for vertices of $D$, and take
separate origins on $D$ and on a second cycle $C=(x_i)$.

\Needspace{8\baselineskip}
\subsection{The reversed path}
\begin{lemma}\label{walklemma}
In a finite cubic graph satisfying~\eqref{scale} and either (I)
or (II), every legal walk from $y_0$ to $z$ is
the unique geodesic between its endpoints and satisfies
\begin{equation}\label{invar}
 A_D(z)=\{0\},\qquad P_D(z)=P_D(y_0).
\end{equation}
\end{lemma}
\begin{proof}
We induct on length for all legal walks simultaneously. For one
edge the assertion follows from externality and disjointness.
In (I) let $y_0x_0$ be the first edge and $C$ the fiber entered,
with next steps $x_0x_1x_2$ when present. In (II) put $x_0=y_0$
and take $C$ through the first two steps $x_0x_1x_2$. Write $2h+1$
for the common length of $C,D$ and $e_i,f_i$ for the edge and exit
labels of $C$.

\caseof{Uniqueness.}
If the walk continues past $x_2$, the suffix from $x_2$ is legal
with initial cycle $C$, since its first step exits $C$. In (II)
the rule on triples of consecutive edges is inherited by every suffix.
By induction
it is the unique geodesic to $z$, with $A_C(z)=\{2\}$ and
$P_C(z)=X_2$. Thus its labels avoid $S(C)$, since a geodesic
cannot change a bit twice. Prepending $e_0,e_1$ gives a geodesic.
As $A_C(z)\ne\varnothing$, $z$ is off $C$. On any geodesic from $x_0$ to $z$ the first exit has its label
in $B_C(z)$, since no bit changes twice. Hence the geodesic
leaves $C$ at $x_2$. The short arc to $x_2$ is unique, and
the rest is unique by induction. In (I)
we may also prepend $y_0x_0$, since $f_0$ is external and avoids
$B_C(z)$ by Corollary~\ref{avoid}. If the walk ends at $x_1$ or
$x_2$, the arc from $x_0$ is unique by girth and the same prepending
is valid by externality.

Thus the whole walk is geodesic, and its part from $x_0$ to $z$
is unique. The first edge of the whole walk is the exit from $D$
at $y_0$. Its label persists in $B_D(z)$ by geodesicity, so
$0\in A_D(z)$.
For the penultimate vertex $z'$ induction gives
$A_D(z')=\{0\}$ and $P_D(z')=P_D(y_0)$. If $A_D(z)=\{0\}$,
\eqref{sole} gives the required projection. Otherwise the last step
adds at least one outside bit, changing at most one bit on $D$.
Either way neither edge of $D$ at $y_0$ can start a geodesic to $z$.
Thus the first edge is forced, proving uniqueness also in (I).
This establishes uniqueness without assuming~\eqref{invar} at
the current length.

\caseof{An additional exit.}
Suppose $|A_D(z)|\ge2$. Among all realized subsets of $B_D(z)$
permitting at least two exits choose an inclusion-minimal one $B$.
Its two indices are adjacent by Lemma~\ref{layers}. One is zero.
Indeed the last step can complete at most two new exit pairs. If
it completes two, disjointness forces each to use just one new
bit. Both were partly present at $z'$, so their indices are $-1,1$
by Corollary~\ref{avoid}. These are at cyclic distance two on $D$.

Write $A(B)=\{0,j\}$, $j=\pm1$, and let $E$ label $y_0y_j$.
Take the paths $P_0,P_1$ of Lemma~\ref{layers} from $y_0,y_j$,
of length $k=\lfloor|B|/2\rfloor\ge2$. For the end $t$ of $P_0$,
\[
 p(y_0)\D p(t)=U_0(k)\subseteq B\subseteq B_D(z)
 \subseteq p(y_0)\D p(z).
\]
Hence $d(y_0,z)=k+d(t,z)$ by~\eqref{scale}. The uniqueness just
proved makes $P_0$ an initial segment of the walk. In (I), $k=2$
would yield a hexagon or heptagon containing a matching edge.
Both are excluded for pentagons by Proposition~\ref{prop:penthex}. For seven-vertex fibers the girth
excludes hexagons and every heptagon is a fiber. Thus $k\ge3$ in (I).

\caseof{Reversal.}
Compare the reversed labels in~\cite[Theorem~3.1]{Wang}.
Put $(a,H)=(2,f_0)$ in (I) and $(1,\varnothing)$ in (II).
Since $k\ge a+1$, $P_0$ contains $x_0x_1x_2$ and
\[
 U_0(a)=H\cup e_0,\qquad U_0(a+1)=H\cup e_0\cup e_1.
\]
These labels avoid $S(D)$ since $P_0$ uses only bits of $B$.
Take $w$ at level $k-a\ge1$ on $P_1$ and put $U=U_1(k-a)$.
By Lemma~\ref{layers}, $U$ avoids $U_0(a)$. For even $|B|$ it
equals $B\setminus U_0(a)$ and contains $e_1$. For odd $|B|$ the
second intersection formula at $l=a+1$ gives $|U\cap e_1|=1$.

By geodesicity and the description of the suffix,
\[
 U\subseteq B_D(z)\subseteq p(y_0)\D p(z)
   = H\cup e_0\cup e_1\cup B_C(z)
\]
with disjoint union. Since $p(w)\D p(y_0)=E\cup U$, we obtain
\begin{equation}\label{reversal}
 p(w)\D p(x_0)=E\D H\D J\D V,\qquad
 \varnothing\ne J=U\cap e_1,\quad V=U\setminus J\subseteq B_C(z).
\end{equation}
Here $E\subseteq S(D)$ avoids $H\cup U$. If $z=x_2$ then
$B_C(z)=\varnothing$. Otherwise $A_C(z)=\{2\}$. Thus $V$ avoids
$f_0$ by Corollary~\ref{avoid} and contains no whole exit label
except possibly $f_2$.
If $E$ avoids $S(C)$, the projection of $w$ differs from $X_0$
precisely on $J\subseteq e_1$. By Section~\ref{sec:coords} at least
one of $h+1,h+2$ is then a weak minimum.

\caseof{Case (I).}
Since $p(y_j)\D p(x_0)=f_0\cup E$, if $E$ met $S(C)$ at most one
outside bit would supplement $f_0$. Then $A_C(y_j)=\{0\}$ but
$P_C(y_j)\ne X_0$, contradicting~\eqref{sole}. Nor can $E=f_l$
for $l\ne0$, since $f_0\cup f_l$ would be a minimal realized
support of size four and give a hexagon by Lemma~\ref{layers}.
Hence $E$ avoids $S(C)$ and $A_C(y_j)=\{0\}$.

By~\eqref{reversal} the outside support of $w$ is $f_0\cup E\cup V$.
By Corollary~\ref{avoid}, $E$ contributes no bit to exits at distance
at least two from $0$. This excludes both $h+1,h+2$ when $h=3$,
and index $3$ when $h=2$, since $V$ cannot supply either pair.
On the pentagon, $4=-1$ is adjacent to $0$ but at distance two from
$2$, so $V$ contributes no bit of $f_4$ by Corollary~\ref{avoid}
or is empty. Also $E\ne f_4$. Thus neither possible weak minimum
is available, contrary to~\eqref{minimum}.

\caseof{Case (II).}
At $x_0=y_0$ the first label is $e_0$, so $E=f_0$ or $e_{-1}$.
For $E=f_0$, $w$ is off $C$ and only $0,2$ can be available,
contradicting the weak minimum at $4$ or $5$. For $E=e_{-1}$,
\[
 p(w)\D p(x_{-1})=J\cup V\ne\varnothing .
\]
On a heptagon $e_{-1},e_{-2}$ meet $e_1$ in zero and one bits,
respectively. Neither lies in $J\cup V$, as $V$ is outside $C$.
Also $f_{-1}$ is external and not contained in $V$. Thus no edge
can start a geodesic from $x_{-1}$ to $w$, a contradiction.
\end{proof}

\subsection{Completion of the classification}\label{sec:positive}
\begin{proof}[Proof of Theorem~\ref{main}]
Suppose $G$ is a finite connected nonbipartite cubic vertex-transitive $\ell_1$-graph. By Theorem~\ref{largebound} we have $3\le g\le7$.
Theorem~\ref{thm:triangles} settles $g=3$, and Proposition~\ref{smallresult}
settles $g=4,5$ except for a partition into pentagons. This gives (I)
by Proposition~\ref{prop:penthex}. Proposition~\ref{six} excludes $g=6$.
For $g=7$ Proposition~\ref{seven} gives (I) or (II). Both rules in
Section~\ref{sec:config} allow indefinite continuation, whereas
Lemma~\ref{walklemma} bounds each walk by the finite diameter.

Conversely, the listed graphs are cubic, vertex-transitive and
nonbipartite. For the three exceptional graphs use
\cite[Fact~(5.6)]{DezaLaurent}, and for odd prisms the product
embedding~\cite[Section~4]{DP} with a doubled layer coordinate.
\end{proof}

\begin{proof}[Proof of Corollary~\ref{all}]
Apply~\cite{RothWinkler} and Marc's list~\cite[Theorem~1.1]{Marc}
to the bipartite case. The Petersen and Desargues graphs, of orders
$10,20$ and girths $5,6$, violate $|E|\le g(|V|-2)/(g-2)$ for
planar graphs. The others are polyhedral, the cubic permutahedron
being the truncated octahedron.
\end{proof}

\section{Edge deletion and five-point obstructions}\label{sec:examples}
\subsection{An antipodal subgraph}
Let $M$ be the distance matrix of $(a_1,a_2,w,b_1,b_2)$ in
\eqref{eq:pentagon}, with $w=a_3$. Put $z=(1,1,0,-1,-1)^{\mathsf T}$
and write $\mathbf e_v$ for the unit vector at $v$. If
\begin{equation}\label{five}
 Mz=\delta\mathbf e_w,\qquad \delta>0,
\end{equation}
then $L-R=(z+\mathbf e_w)^{\mathsf T}M(z+\mathbf e_w)/2=\delta$.
The same points disprove negative type. Indeed, for
$h=\mathbf e_w-\mathbf e_{b_1}$ the zero-sum vector $z+th$ gives
\[
 (z+th)^{\mathsf T}M(z+th)=2t\delta-2t^2d(w,b_1)>0
 \qquad(0<t<\delta/d(w,b_1)).
\]

We extend the obstruction of Klav\v zar and Lipovec~\cite[Lemma~2.1]{KL}
for isometric even prisms in bipartite graphs. We use the symmetric
even graph condition of G\"obel and Veldman~\cite{GV}, which is
stronger than uniqueness of the farthest vertex.
\Needspace{9\baselineskip}
\begin{theorem}[Antipodal obstruction]\label{antdel}
Let $F$ be an isometric subgraph of $G$ with $D=\operatorname{diam}F\ge2$.
Suppose $F$ is not an even cycle and every $z\in V(F)$ has an
antipode $\bar z$ satisfying
\begin{equation}\label{antid}
 d_F(z,w)+d_F(\bar z,w)=D\qquad(w\in V(F)).
\end{equation}
For each $e=uv\in E(F)$, $G-e$ is connected. Put $\delta=d_{G-e}(u,v)-1$.
On some five vertices of $F$ the metric $d_{G-e}$ fails negative type
and violates~\eqref{eq:pentagon} with excess $\delta>0$.
Moreover $c_1(G-e)\ge1+\delta/(3D)$.
\end{theorem}
\begin{proof}
Write $d=d_F$. The antipodal map is an involutory automorphism
by~\eqref{antid} and~\cite[Proposition~13]{GV}. We seek $x,\bar x$
outside $\{u,v,\bar u,\bar v\}$ whose distances to $u,v$ survive
deletion. Any $x$ equidistant from $u,v$ works, since then $\bar x$
is also equidistant and no geodesic to either end can use $uv$.

Otherwise the sets $U,V$ of vertices nearer to $u,v$, respectively,
are interchanged by the antipodal map. By~\cite[Theorem~17]{GV},
$F$ is $3$-connected, hence $3$-edge-connected. Take a crossing edge
$x'x$ other than $uv,\bar v\bar u$, with $x'\in U$, $x\in V$.
It avoids the four excluded vertices, each incident with just one
crossing edge. Since distances to $u,v$ differ by one on each shore,
$d(u,x')=d(v,x)$. Thus a geodesic from $u$ to $x'$ avoids $uv$
and extends to one to $x$. Similarly $v$ reaches $\bar x$ via
$\overline{x'}$. The distances to the nearer ends are unchanged.

In either case the surviving paths through $x$ reconnect $u$ and $v$. A geodesic from $\bar u$ using $uv$
must end at $u$, since $d(\bar u,v)=D-1$ and $d(\bar u,u)=D$.
Going via $x$ preserves
$d(u,\bar u)$ and going via $v$ preserves $d(x,\bar x)$ by~\eqref{antid}.
Hence among $(u,\bar u,v,x,\bar x)$ only $d(u,v)$ changes, also in
$G-e$ by isometry. The old matrix annihilates $z$ by~\eqref{antid},
giving~\eqref{five} after deletion. Since $R=3D$, applying
\eqref{eq:pentagon} to an optimal normalized embedding gives
$(3D+\delta)/c_1(G-e)\le3D$.
\end{proof}

\subsection{The edge orbits}\label{sec:deletionorbits}
\begin{proof}[Proof of Theorem~\ref{delete}]
Consider the graphs in Corollary~\ref{all}. For even prisms take
antipodes in both factors, and for the Desargues graph take complements
in the middle two levels of the five-cube. The other three bipartite
exceptions are mirror graphs~\cite[Theorem~5 and p.~62]{BKLM}.
By~\cite[Lemma~2.1 and its proof]{Mirror} each vertex has a partner
at distance equal to the isometric dimension. Their words in a
minimum-dimensional cube embedding are complementary. All satisfy~\eqref{antid},
as does the dodecahedral graph with $D=5$~\cite[Section~4.6]{DezaLaurent}.
Theorem~\ref{antdel} applies.

\emph{Odd prisms.} Denote corresponding vertices by $x_i,y_i$,
with indices modulo $2k+1$. For a rim deletion $x_0x_1$ the
replacement distance $t$ is two for $k=1$ and three otherwise,
since a longer odd prism has squares through each edge but no triangles.
Both ends still reach $x_{-k}$ in $k$ steps, and cross-layer pairs
can travel along the intact rim. For a rung deletion $x_0y_0$ with
$k\ge2$, only the deleted pair changes distance, to three.
Every other cross-layer pair can use a rung at a nonzero end index.
For the five vertices in Table~\ref{tab:prism} the two within-pair
distances are $a+b$ and the matrix of cross distances has rows
$(a,b)$ and $(b,a)$. Thus~\eqref{five} holds with $\delta=S_A-S_B>0$.
\begin{center}
\begin{minipage}{.96\linewidth}
\captionof{table}{Five vertices in $(C_{2k+1}\square K_2)-e$. The two
rims have vertices $x_i,y_i$ with rungs $x_i y_i$ and indices modulo
$2k+1$. For a rim deletion $t=2$ if $k=1$ and $t=3$ otherwise.}
\label{tab:prism}
\centering
\begin{tabular}{@{}ccccc@{}}
\toprule
 $e$ & $(a_1,a_2,w,b_1,b_2)$ & $(a,b)$ & $S_A$ & $S_B$\\
\midrule
 $x_0x_1$ &$(x_0,y_{-k},x_1,x_{-k},y_0)$&$(k,1)$&$t+k+1$&$k+2$\\
 $x_0y_0\ (k\ge2)$&$(x_0,y_0,x_k,x_1,y_{-1})$&$(1,2)$&$2k+1$&$2k$\\
\bottomrule
\end{tabular}
\par\smallskip\footnotesize
$a=d(a_1,b_1)$, $b=d(a_1,b_2)$, $S_A=\sum_i d(w,a_i)$ and
$S_B=\sum_i d(w,b_i)$ in the graph after deletion.
\end{minipage}
\end{center}

\emph{The Petersen graph.} Label vertices by two-subsets $ij$ of
$\{1,\ldots,5\}$, adjacent by disjointness. By symmetry delete the
edge between $12$ and $34$. Their new distance is four by girth
and the path $12,35,24,15,34$. Each end is now at distance three
from the two remaining neighbors of the other end, since
the unique two-step routes are broken and the path supplies
replacements by symmetry. All other distances are unchanged, as no
other geodesic of length at most two uses the deleted edge.
Thus $(12,14,15,35,23)$ gives $L=9>8=R$.

For $i\in\{1,2\}$ and $j\in\{3,4\}$ put $p_1=q_3=1$, $p_2=q_4=-1$.
Define unit vectors in $\mathbb R^6$ by
\[
\begin{aligned}
 F_{12}&=-\mathbf e_1,\qquad F_{34}=\mathbf e_1,\\
 F_{ij}&=(0,\sqrt3,\sqrt3\,p_iq_j,p_i,q_j,0)/\sqrt8,\\
 F_{i5}&=(1/2,1/\sqrt6,0,-p_i/\sqrt2,0,1/\sqrt{12}),\\
 F_{j5}&=(-1/2,1/\sqrt6,0,0,-q_j/\sqrt2,1/\sqrt{12}).
\end{aligned}
\]
Among the last eight vectors distinct pairs have inner product
$1/2$ for disjoint sets and zero otherwise. The first coordinates
give the distances to $12,34$, so $d_{G-e}(u,v)=2-2\langle F_u,F_v\rangle$.
For $\sum a_u=0$ the quadratic form is $-2\|\sum a_uF_u\|_2^2\le0$.

Finally $K_4-e$ is a quadrilateral with one diagonal. Deleting
$x_0y_0$ from the triangular prism gives the outer cycle
$x_0,x_1,y_1,y_0,y_2,x_2$ with chords $x_1x_2,y_1y_2$.
Both graphs are outerplanar, hence $\ell_1$-embeddable
by~\cite[Proposition~3]{CDG}, which also excludes outerplanarity
in the preceding cases.
\end{proof}

A cubic partial cube without squares has girth six~\cite{MarcG}
and hence is the Desargues graph~\cite{HXX,Wang}. Thus any further
example in Klav\v zar's nonplanarity question~\cite{Klavzar} and any
counterexample to edge-criticality~\cite{BKLM} must contain a square.
The latter must also fail~\eqref{antid} by Theorem~\ref{antdel}.

\Needspace{9\baselineskip}
\section{Isometric balls in cubic expanders}\label{sec:local}
By Theorem~\ref{main} a finite connected nonbipartite cubic vertex-transitive graph
of girth at least six cannot embed isometrically in $\ell_1$.
We show that this failure need not be detected in any one ball of
logarithmic radius. Balls carry the ambient metric of
Section~\ref{sec:dist}. For a local
condition based on cardinality see~\cite{CMM}. A $2$-arc is an
ordered nonbacktracking path of length two. We call a family of
graphs \emph{expanders} if the edge boundary of every vertex set $S$
satisfies $|\partial S|\ge\eta\min\{|S|,|V(G)|-|S|\}$ for a fixed
$\eta>0$. All logarithms without a subscript are natural.
\begin{theorem}[Local and global embeddings]\label{local}
For each integer $m\ge7$ there are constants $c_m,\alpha_m>0$ and
a sequence of finite connected nonbipartite cubic expanders $G$ of
girth $m$ and orders $N\to\infty$ whose full automorphism groups act
regularly on $2$-arcs. For every vertex $x$ and every integer
$1\le r\le\operatorname{diam}G$,
\[
 c_1\bigl(B_G(x,\lfloor c_m\log N\rfloor),d_G\bigr)=1,\qquad
 \alpha_m r\le D_r(G)\le r.
\]
In particular $c_1(G)=\Theta_m(\log N)$. For even $m$ the odd girth
is also $\Theta_m(\log N)$.
\end{theorem}

Thus a single map on all balls of radius $R_0=\lfloor c_m\log N\rfloor$
with a common normalization has optimal distortion
$D_{\min\{2R_0,\operatorname{diam}G\}}(G)=\Theta_m(\log N)$.
For the global lower bound see~\cite[Corollary~4.1]{JV}.

\begin{lemma}[Distortion from expansion]\label{lem:orbitbound}
Let $X$ be a finite connected $k$-regular vertex-transitive graph
with $k>0$ and edge expansion at least $\eta>0$. Then
$\eta r/k\le D_r(X)\le r$ for every integer $1\le r\le\operatorname{diam}X$.
\end{lemma}
\begin{proof}
Give each edge capacity one, half per orientation, and distribute
unit demand uniformly on ordered pairs $(u,v)$ at distance $r$.
Both marginals are uniform by transitivity. Thus a cut with shore
$S$ separates demand at most $2\min\{|S|,N-|S|\}/N\le2|\partial S|/(\eta N)$,
where $N=|V(X)|$. For an optimal normalized map with induced
pseudometric $\rho$, the sparsest cut formula~\cite[(2)]{CKN} gives
\[
 \frac r{D_r(X)}\le\mathbb E\rho(u,v)
 \le\frac{2}{\eta N}\sum_{xy\in E(X)}\rho(x,y)\le\frac k\eta .
\]
The unit equilateral metric gives the upper bound.
\end{proof}

\subsection{Congruence quotients and isometric balls}\label{sec:cong}
Let $T_m$ be the skeleton of the regular hyperbolic tiling $\{m,3\}$,
$m\ge7$. If a $t$-cycle bounds a disc with $u$ interior vertices and
$v$ incidences of boundary vertices with nonboundary edges in the
disc, Euler's formula and the degree and face sums give
$2t=2m+(m-6)u+(m-2)v$. Thus the shortest cycles are precisely the
facial $m$-cycles.

For logarithmic injectivity radii see~\cite[Theorem~18]{MSI}, and
for expanding quotients of hyperbolic Coxeter systems, including
$[m,3]$, see~\cite[Corollary~1.2 and Sections~4--5]{CLST}.
We follow the free-subgroup method of Long, Lubotzky and
Reid~\cite[Propositions~2.1, 3.1 and Lemma~3.2]{LLR}.

Let $o$ be a vertex, $P$ the midpoint of an incident edge and $Z$
the center of a face on that edge. The triangle $oPZ$ has angles $\pi/3,\pi/2,\pi/m$. Products
of side reflections give the half-turn $a$ about $P$ and a rotation
$b$ of order three about $o$ generating the orientation-preserving
triangle group $\Gamma=\Delta(2,3,m)$. It acts transitively on arcs
with vertex stabilizer $H=\langle b\rangle$ at $o$. The neighbors of
$gH$ are $gb^jaH$, $j=0,\pm1$. In the upper half-plane put
$o=i$, $P=it$, $t>1$. Lifts of $a,b$ to $\mathrm{SL}_2(\mathbb R)$ are
\[
 A=\begin{pmatrix}0&t\\-1/t&0\end{pmatrix},\qquad
 B=\begin{pmatrix}1/2&\sqrt3/2\\-\sqrt3/2&1/2\end{pmatrix}.
\]
Since $\cosh(\log t)=\cos(\pi/m)/\sin(\pi/3)$ by the hyperbolic
cosine rule, their entries lie in a number field $K$.

Choose an integral generator $\theta$ of $K/\mathbb Q$ with minimal
polynomial $f$ and an integer $M\ge1$ such that $MA,MB,MB^{-1}$
have entries in $\mathbb Z[\theta]$. Fix $u\in\mathbb Z$ with $c=f(u)\ne0$.
Since $f\in\mathbb Z[X]$, $f(u+c\,n!)\equiv c\pmod{c\,n!}$.
Thus $f(u+c\,n!)/c$ is an integer congruent to $1$ modulo $n!$,
and its absolute value tends to infinity. For all sufficiently large $n\ge M$
it has a prime divisor $p>n$. Sending $\theta$ to $u+c\,n!$ modulo $p$
defines a reduction $\mathbb Z[\theta,1/M]\to\mathbb F_p$ since
$p\mid f(u+c\,n!)$. It induces $\varphi_p\colon\Gamma\to Q=\mathrm{PSL}_2(\mathbb F_p)$
as lifts differ only by sign. Put $L_p=\ker\varphi_p$, $G_p=T_m/L_p$
and write $|\gamma|$ for word length in $a,b,b^{-1}$.

\begin{lemma}[Kernel displacement]\label{lem:displacement}
For some $\lambda>0$ and all sufficiently large primes in this
sequence, every $1\ne\gamma\in L_p$ satisfies $|\gamma|\ge4\lambda\log p$ and
\begin{equation}\label{move}
 d_{T_m}(x,\gamma x)\ge\lambda\log p\qquad(x\in V(T_m)).
\end{equation}
The quotient $G_p$ is a finite simple cubic arc-transitive graph
of girth $m$. The projection is a covering and maps each ball of
radius $R=\lfloor\lambda\log p/5\rfloor$ isometrically onto the
corresponding ball.
\end{lemma}
\begin{proof}
Lift a shortest word for $1\ne\gamma\in L_p$ to a matrix
$W\ne\pm I$. Choose a sign so that $W\pm I$ reduces to zero.
Let $\xi$ be a nonzero entry of $M^{|\gamma|}(W\pm I)$.
As $\xi\in\mathbb Z[\theta]$, the characteristic polynomial of
multiplication by $\xi$ on $K$ over $\mathbb Q$ is monic with
integer coefficients. Since $\xi$
is a root and reduces to zero, $p$ divides the constant term,
which is $\pm N_{K/\mathbb Q}(\xi)$. Bounding the matrix products
under every embedding of $K$ gives $p\le C^{|\gamma|}$ for a fixed
$C>1$. Take $\lambda=1/(4\log C)$.

By the coset description $|\gamma|\le2d_{T_m}(o,\gamma o)+1$,
allowing a final element of $H$. Applying both estimates to
$g^{-1}\gamma g\in L_p$ gives~\eqref{move} at $x=go$ for large $p$.
Displacement greater than two prevents identifications in any
ball of radius one. Since edges lift at each representative,
the projection is a covering onto a simple cubic graph, finite since
$L_p$ has finite index and arc-transitive by normality.

Path lifting gives surjectivity on balls. A shortcut between
images of $x,y$ in a ball of radius $R$, including an identification,
would lift from $x$ to $\gamma y\ne y$ with
$d_{T_m}(y,\gamma y)\le2d_{T_m}(x,y)\le4R$, contradicting~\eqref{move}.
For $R\ge m$ a facial cycle projects injectively and any shorter
cycle in $G_p$ would lift inside such a ball.
\end{proof}

\subsection{Expansion and symmetry}
\begin{lemma}\label{lem:transfer}
For all sufficiently large primes in Lemma~\ref{lem:displacement},
$\varphi_p$ is onto and $G_p$ has order $N=p(p^2-1)/6$ and edge
expansion at least $\eta>0$ independent of $p$.
\end{lemma}
\begin{proof}
Put $a_j=b^jab^{-j}$, $j=0,1,2$. The products $a_0a_1,a_0a_2$
translate along the lines through $P,bP$ and $P,b^2P$, respectively.
These lines meet at $P$ and have four distinct ideal endpoints.
Choose disjoint small neighborhoods of the endpoints on the ideal
circle. Sufficiently large fixed powers $s_1,s_2$ of the translations
and their inverses each map the complement of the repelling
neighborhood into the attracting one. No nonempty reduced word
fixes a point outside all four neighborhoods, so $s_1,s_2$ generate
a free subgroup.

Reduce fixed word lifts of $s_1,s_2$ in $A,B,B^{-1}$ and adjoin their
inverses to obtain $S_p\subseteq\mathrm{SL}_2(\mathbb F_p)$. Let $L$
bound the four word lengths. A nonempty reduced word of length $l$ in the two
free generators is nontrivial in $\Gamma$. If its projective
reduction is the identity, it gives a nonidentity element of $L_p$
of word length at most $Ll$ in $a,b,b^{-1}$. Hence $Ll\ge4\lambda\log p$
by Lemma~\ref{lem:displacement}. For large $p$ the four images are
distinct and nonidentity, so reduced relations on $S_p$ project to
reduced relations. Thus
\[
 \operatorname{girth}\bigl(\operatorname{Cay}
 (\mathrm{SL}_2(\mathbb F_p),S_p)\bigr)
 \ge \tau\log_4 p,\qquad \tau=4\lambda\log 4/L>0.
\]
As $\tau$ is independent of $p$, Bourgain and Gamburd~\cite[Proposition~6]{BG}
give connectivity for large $p$. Hence $S_p$ generates
$\mathrm{SL}_2(\mathbb F_p)$ and $\varphi_p$ is onto $Q$.
Applying~\cite[Theorem~3]{BG} with $k=2$ now gives a uniform positive
edge expansion constant $h$ for these four-regular graphs, since
each vertex of the outer boundary accounts for at least one
boundary edge.

Passing to $Q$ preserves the bound $h$ since lifting a cut doubles
both boundary and shore sizes. For the images of $a,b,b^{-1}$ the
bound is $h/(4L)$. Indeed, route each directed edge leaving a shore
along its word. Its first directed step out of the shore, the word
and the step number determine the initial vertex, giving multiplicity
at most $4L$.

By Lemma~\ref{lem:displacement}, $b\notin L_p$, so $|\varphi_p(H)|=3$.
Thus $V(G_p)=L_p\backslash\Gamma/H\cong Q/\varphi_p(H)$ by surjectivity.
Contract the triangles $g\varphi_p(H)$ formed by right multiplication by
$\varphi_p(b)$. Right multiplication by $\varphi_p(a)$ gives the
three distinct neighbors of each contracted vertex by the coset
description and~\eqref{move}. Thus we obtain $G_p$, of order $|Q|/3$.
A union of triangles retains its boundary and loses two thirds of
its vertices, giving $\eta=3h/(4L)$.
\end{proof}

\begin{proof}[Proof of Theorem~\ref{local}]
Use $G_p$ from Lemmas~\ref{lem:displacement} and~\ref{lem:transfer}.
Since $\log N\le3\log p$, the embedding of $T_m$~\cite[Theorem~1(iii)]{DST}
gives the ball assertion with $c_m=\lambda/15$.

Conjugation by $\operatorname{diag}(-1,1)$ sends $A,B$ to $-A,B^{-1}$.
After reduction it preserves $\varphi_p(H)$ and induces a graph
automorphism interchanging neighbors $1,-1$ at the root. With
$\varphi_p(b)$ this gives local action $S_3$, hence $2$-arc transitivity.
By the disc formula in Section~\ref{sec:cong} and ball isometry
for $R\ge m$, every $2$-arc lies on just one $m$-cycle. Fixing the
arc fixes its whole face and, by cubicity, the third neighbor of
each face vertex. This fixes a $2$-arc in each adjacent face and
propagates throughout the quotient by connectivity of the dual
tiling. Hence the full action is regular.

A bipartition would give a quotient of order two of the transitive
group $Q$, impossible since the elementary unipotents generating
$\mathrm{SL}_2(\mathbb F_p)$ have odd order.
Lemma~\ref{lem:orbitbound} gives $\alpha_m=\eta/3$. A radius-$r$ ball
has size at most $3\cdot2^r-2$ and grows by a factor at least
$1+\eta/3$ until it exceeds $N/2$. Hence the diameter, and thus
$c_1(G_p)$, is $\Theta_m(\log N)$. For even $m$ summing face lengths
inside any cycle shows that $T_m$ is bipartite, so $q>2R+1$ by
ball isometry. An edge within a level of a breadth-first tree exists
by nonbipartiteness and yields an odd cycle of length at most
$2\operatorname{diam}G_p+1$.
\end{proof}

\Needspace{9\baselineskip}
\section{Exact distortion of M\"obius ladders}\label{sec:mobius}
Proposition~\ref{smallresult} excluded the nonbipartite M\"obius
ladders of girth four. Here we consider both parities.
The M\"obius ladder $M_{2n}$, $n\ge2$, has vertices in
$\mathbb Z/(2n)\mathbb Z$, rim steps $\pm1$ and rungs of step $n$.
The rows $0,\ldots,n-1$ and $n,\ldots,2n-1$, joined crosswise
at their ends, exhibit it as $Q_{2,n}$ of Wang and Zhang
\cite[Theorem~4.1, Case~1]{WZ},
who proved that only $M_4\cong K_4$ is an $\ell_1$-graph.
Alahmadi et al.~\cite[Sections~2 and~8]{AA} conjectured that for
$n\ge3$ no map into a halved cube preserves all distances at most two.

\Needspace{11\baselineskip}
\begin{proposition}[Distortion of M\"obius ladders]\label{prop:mobius}
For integers $n\ge3$ and $1\le r\le\lceil n/2\rceil$,
\[
 D_r(M_{2n})=\frac{r(n-r+1)}{r(n-r)+1}.
\]
In particular $D_2(M_{2n})=(2n-2)/(2n-3)$. No single map into
$\ell_1$ is optimal at two distinct radii $r\ge2$ in this range.
For $r\ge2$, in any cut decomposition of an optimal induced
pseudometric, each positive cut crossing a rung has a shore of
$n-r+1$ consecutive rim vertices.
\end{proposition}

\subsection{The rim inequality and optimal maps}
At rim separation $0\le s\le n$ the distance is
$d(s)=\min\{s,n+1-s\}$, since the steps commute and a shortest
path uses at most one rung. Thus the diameter is $\lceil n/2\rceil$.
Put $N_a(\rho)=\sum_{i=0}^{2n-1}\rho(i,i+a)$.
\begin{lemma}\label{lem:rim}
For integers $n\ge3$ and $2\le r\le\lceil n/2\rceil$ put $t=r-1$ and $B=n-t$.
For every $\ell_1$ pseudometric $\rho$ on $V(M_{2n})$,
\begin{equation}\label{eq:mob-cut}
 N_B(\rho)\le tN_1(\rho)+(1-t/B)N_n(\rho).
\end{equation}
If a cut crossing a rung attains equality, one shore consists
of $B$ consecutive rim vertices.
\end{lemma}
\begin{proof}
By~\eqref{eq:cuts} consider a cut crossing $m=N_1$ rim edges and
$j=N_n/2$ rungs. Here $1\le t<B<n$ and $m$ is positive and even.
For $j\ge B$ the right side is at least $tm+2(B-t)$.
If $m=2$ this is $2B\ge N_B$, since summing the triangle
inequalities along the $2n$ forward arcs of length $B$ gives
$N_B\le BN_1$.
If $m\ge4$ it is at least $2n\ge N_B$.

For $j<B$ take the two forward rim arcs of length $t$ starting at
$i,i+n$, $0\le i<n$. Let $q_i$ count their cut edges and $p_i$
the separated pairs among $\{i,i+n+t\},\{i+n,i+t\}$.
Then $\sum q_i=tm$ and $\sum p_i=N_B$ since $n+t\equiv-B\pmod{2n}$.
If some rung joining corresponding vertices is uncut, switch arcs
there to join the pairs, using each rim edge of the arcs once in
total. Thus $p_i\le q_i$. Otherwise $p_i\le q_i+2$.
Breaking the cyclic list at an uncut rung, each run of $a$ cut
rungs contributes $(a-t)_+=\max\{a-t,0\}$ exceptional indices.
Their total is at most $(j-t)_+$, whence
\[
 N_B\le tm+2(j-t)_+\le tm+2(1-t/B)j .
\]

The last inequality is strict for $0<j<B$. In the case $j\ge B$
the bound is strict if $j>B$ or $m>4$. Equality with $j>0$ thus requires
$j=B$ and $m\in\{2,4\}$. If $m=4$, then $N_B=2n$ and the shift
by $B$ exchanges shores, permuting the four cut rim edges. Each
edge orbit has length the order of $B$ modulo $2n$, which cannot
divide four since $2n<4B<4n$. Hence $m=2$. Both shores are intervals,
and each vertex of the shorter one has its rung neighbor outside,
so its size is $j=B$.
\end{proof}

\begin{proof}[Proof of Proposition~\ref{prop:mobius}]
Use the unit equilateral metric for $r=1$. Otherwise keep the
notation of Lemma~\ref{lem:rim}. For a normalized map of distortion
$D$ on the required pairs, $N_1,N_n\le2n$ and $d(B)=r$. Hence
\eqref{eq:mob-cut} gives $2nr/D\le N_B\le2n(r-t/B)$, or
$D\ge rB/(rB-t)$.

For the reverse inequality, assign weight $1/(2B)$ to each of the $2n$ rim intervals of size
$B$ and add $1-1/B$ times the $C_n$ metric pulled back modulo $n$.
The $C_n$ metric is half the sum of the $n$ cyclic interval cuts
of size $\lfloor n/2\rfloor$, counted with multiplicity. Since
$2\min(s,B)$ rim intervals separate a pair at separation $s$, we get
\[
 \rho(s)=\frac{\min(s,B)}B+(1-1/B)\min\{s,n-s\}.
\]
For $s\le n/2$, $\rho(s)=d(s)=s$. Otherwise put $h=n-s$.
If $d(s)\le r$, then $0\le h\le t$, so $s\ge B$ and
$\rho(s)/d(s)=1-h/[B(h+1)]$, minimized at $h=t$.
This attains the bound.

Optimality forces $N_1=N_n=2n$ and equality in~\eqref{eq:mob-cut}
for every positive cut. Since $N_n>0$, at least one such cut crosses a rung.
By Lemma~\ref{lem:rim} its smaller shore has size $B<n$, determining
$r$. Edge normalization is independent of $r$, so the map cannot
be optimal at another radius at least two.
\end{proof}

Since $D_2>1$ and halved cube distance is half the Hamming distance,
the conjecture in~\cite[Section~8]{AA} follows. At the diameter we obtain
\[
 c_1(M_{4h})=\frac{h(h+1)}{h^2+1}\quad(h\ge2),\qquad
 c_1(M_{4h+2})=\frac{(h+1)^2}{h^2+h+1}\quad(h\ge1).
\]
Thus $D_r\to1$ uniformly in $r$ as $n\to\infty$.

\subsection{Individual balls and five-point witnesses}
For $n\ge3$ the infinite ladder $\mathbb Z\square K_2$ with its
Manhattan metric covers $M_{2n}$ by $(i,a)\mapsto i+na\bmod 2n$.
Distinct lifts of one vertex are at distance at least $n+1$.
For $R_0=\lfloor(n+1)/4\rfloor$ any two points in a lifted ball
of radius $R_0$ are at distance at most $2R_0$, whereas any other
lift of the second is at distance at least $n+1-2R_0\ge2R_0$
from the first. Thus path lifting gives separate isometries of the
balls into $\ell_1$.

Substitution in $d(s)$ gives the violations of~\eqref{eq:pentagon}
in Table~\ref{tab:ladder}. For $n\ge5$ these witnesses use distances
greater than two.
\begin{center}
\begin{minipage}{.96\linewidth}
\captionof{table}{Five-point obstructions in $M_{2n}$. Vertices are
numbered modulo $2n$ along the rim. The sum $L$ is taken within the
two sets of vertices, and $R$ between them.}
\label{tab:ladder}
\centering
\begin{tabular}{@{}ccccc@{}}
\toprule
 $n$ & $(a_1,a_2,a_3)$ & $(b_1,b_2)$ & $L$ & $R$\\
\midrule
 $2k\ge4$ &$(0,k,2k+1)$&$(1,k+2)$&$3k+2$&$3k+1$\\
 $2k+1\ge3$ &$(0,k+1,2k+2)$&$(1,k+2)$&$3k+5$&$3k+3$\\
\bottomrule
\end{tabular}
\end{minipage}
\end{center}

\Needspace{7\baselineskip}
\phantomsection
\pdfbookmark[1]{Concluding remarks}{discussion}
\section*{Concluding remarks}
Theorem~\ref{largebound} holds without vertex-transitivity. Is its
bound attained? More precisely, can a finite connected cubic
$\ell_1$-graph have girth seven? The incidence count in
Proposition~\ref{seven} uses transitivity, whereas the exclusion of
the two configurations in Lemma~\ref{walklemma} does not.

Theorem~\ref{delete} and Table~\ref{tab:ladder} suggest another question.
Does every finite connected nonbipartite cubic vertex-transitive
graph outside Theorem~\ref{main} violate~\eqref{eq:pentagon} on
five vertices? For bipartite graphs the inequality characterizes
partial cubes~\cite[Corollary~2.2]{Avis}. In Theorem~\ref{local}
with $m=7$, any witness must have diameter greater than
$\lfloor c_7\log N\rfloor$, since otherwise it lies in an isometrically
embeddable ball about one of its vertices.

\phantomsection
\pdfbookmark[1]{Acknowledgments and declarations}{declpage}
\section*{Acknowledgments and declarations}
This work was supported by the National Natural Science Foundation
of China (grant 12671419) and the Natural Science Foundation of
Shandong Province (grant ZR2024MA073).

\smallskip\noindent\textbf{Data availability.} No external data were used.

\smallskip\noindent\textbf{Conflict of interest.} The author declares no conflict of interest.

\Needspace{8\baselineskip}
\phantomsection
\pdfbookmark[1]{References}{bibpage}

\begingroup
\linespread{.97}
\endgroup

\appendix
\section{Positive cuts and automorphisms}\label{sec:affine}
\begin{proposition}\label{thm:cutorbits}
Let $\mathcal B$ be the positive cuts of a finite connected
$\ell_1$-rigid graph $G$. For every subgroup $X\le\Aut(G)$ the
numbers of orbits satisfy
$\#(\mathcal B/X)\le\#(E(G)/X)$.
\end{proposition}
\begin{proof}
By rigidity $X$ permutes $\mathcal B$ preserving weights. Put
$A_{uv,B}=\delta_B(u,v)$ for $uv\in E(G)$, $B\in\mathcal B$.
In the representation of Lemma~\ref{binary} these cuts are exactly
the nonconstant column cuts. Thus every $x,y$-geodesic crosses $B$
exactly $\delta_B(x,y)$ times~\cite[Lemma~4.2(1)]{DSh}.
If $Az=0$, summing along geodesics gives
$\sum_B z_B\delta_B(x,y)=0$ for all $x,y$.
The positive cut metrics are linearly independent by
\cite[Fact~(4.3)]{DezaLaurent}. Hence $A^{\mathsf T}$ has full row
rank, and Block's orbit lemma~\cite[Theorem~2.1]{Block} applies
in the form of~\cite[Lemma~17(ii)]{DB}.
\end{proof}

For a graph in Corollary~\ref{all} other than $K_4$, each edge
orbit meets the star of a fixed vertex. Thus by Lemma~\ref{binary}
and Proposition~\ref{thm:cutorbits} there are at most three automorphism orbits of positive cuts, and
just one in the edge-transitive case.

Let $E_m$ be the even words in $\mathbb F_2^m$ and
$W_m=E_m\rtimes S_m$ act by translations and coordinate permutations.
Writing $ij$ for the word supported on $\{i,j\}$, take
\[
 (p_1,p_2,p_3)=(12,34,56)\quad(m\ge6)
 \qquad\text{or}\qquad (12,13,45)\quad(m\ge5).
\]
Set $g_i(x)=p_i+\sigma_i x$ with $\sigma_i\in S_m$, and put
$C=\langle g_1,g_2,g_3\rangle\cdot0$. Require all columns to be
nonconstant, the words of weight two to be precisely the $p_i$,
and every nonzero word to contain the support of some $p_i$ in
its support. Join words at Hamming distance two to form $G_C$.

\begin{proposition}\label{prop:affine}
Up to coordinate permutations the sets $C$ parametrize the
isomorphism classes in Corollary~\ref{all} other than $K_4$.
For the setwise stabilizer $T$ of $C$ in $W_m$ restriction gives
a split exact sequence
\[
 1\longrightarrow(\mathbb Z/2\mathbb Z)^b\longrightarrow T
 \longrightarrow\Aut(G_C)\longrightarrow1,
\]
where $b$ counts pairs of identical columns.
\end{proposition}
\begin{proof}
The group generated by the $g_i$ acts transitively by Hamming
isometries. Zero has
three neighbors inducing at most one edge. To join two words move
the first to zero, step to a suitable $p_i$ and pull the step back.
This reduces Hamming distance by two, proving connectedness
and~\eqref{scale} by iteration.

Conversely, use Lemma~\ref{binary} with root zero and no constant
columns. By rigidity the words are unique up to coordinate
permutation. Translating the image of zero back to zero shows that
each automorphism $a$ lifts to $x\mapsto a(0)+\sigma_a x$.
By Theorem~\ref{thm:triangles} the root neighbors induce at most
one edge. Their supports meet precisely for adjacent neighbors,
giving one of the two triples. Lift automorphisms sending zero to
the $p_i$ to obtain $g_i$. Their orbit of zero contains the neighbors
of each of its vertices by transitivity on the orbit, hence all
vertices by connectedness. The first step of a geodesic from zero
gives the support condition. Transitivity allows any isomorphism to
be made root-preserving, proving the bijection.

The kernel fixes zero and permutes equal columns, of multiplicity
at most two. Number the copies of each cut. Each automorphism
preserves multiplicities and has a unique lift matching copies
with the same number, since its translation is prescribed. These
lifts compose, giving the splitting.
\end{proof}

\section{The graph of coordinate pairs}\label{sec:pairs}
In~\eqref{scale} with no constant columns, let $H$ have the
coordinates as vertices and the distinct edge labels as edges.
Deza and Shpectorov~\cite[Section~2, Steps~5--6]{DSh} use the
labels of a spanning tree. Here we use all labels. For $K_4$-free
graphs $H$ is intrinsic by Lemma~\ref{binary}. In
Proposition~\ref{prop:affine} it has at most three edge orbits under
the induced coordinate action, since every edge can be moved to
a root edge. Put $Z(uv)=\{x:d(x,u)=d(x,v)\}$.

\begin{proposition}\label{labelodd}
For a connected graph represented as above, $Z(e)=\varnothing$
if and only if the label of $e$ forms a $K_2$ component of $H$.
Otherwise some edge with this label lies on an isometric odd cycle,
and the label lies on an odd cycle in $H$.
\end{proposition}
\begin{proof}
Translate one end of $e$ to zero. Equidistance means using exactly
one bit of its label. Thus $Z(e)=\varnothing$ precisely when the
two columns agree, or equivalently by connectedness, always change
together.

For $z\in Z(e)$ close $e$ by geodesics to $z$ from its ends.
Each changes only one bit of the label, so the label occurs just
once on the walk. Its multiplicity modulo two is linear on the
binary cycle space, generated by isometric cycles
\cite[paragraph before Lemma~9]{BC}. Some such cycle therefore
uses the label an odd number of times. By Lemma~\ref{cycle} its
length is odd, say $2h+1$, and its labels read in steps of $h$
form a simple odd cycle in $H$.
\end{proof}

\begin{corollary}\label{mixed}
Among the graphs in Theorem~\ref{main} the edges with $Z(e)=\varnothing$
are precisely the rungs of odd prisms.
\end{corollary}
\begin{proof}
Across a rung the two distances differ by one. Every other edge
lies on an isometric odd cycle whose opposite vertex is equidistant.
\end{proof}

For an odd prism $H=C_q\mathbin{\dot\cup}K_2$ by Lemma~\ref{cycle}
and the doubled layer coordinate. For the next two embeddings
see~\cite[Section~4.6]{DezaLaurent}, \cite[Table~2]{AA}.

For the Petersen graph $H=K_6$. Indeed its six-column representation
\cite[Fig.~1]{DezaLaurent} has no repeated columns by
Proposition~\ref{labelodd} and Corollary~\ref{mixed}.
Edge-transitivity and Proposition~\ref{thm:cutorbits} make $H$
vertex-transitive. Thus $|E(H)|$ is a multiple of three. It divides
fifteen since each label occurs equally often, and is at least five
by a pentagon. Hence it is fifteen.

For the dodecahedral graph $H$ is the Petersen graph. Write the
edges as $u_i u_{i+1},u_i v_i,v_i v_{i+2}$ modulo ten. The radius-two
ball at $u_i$ consists of $u_j,v_j$ for $i-2\le j\le i+2$.
At $v_i$ it contains the same $u_j$ and the five $v_j$ with
$j\equiv i\pmod2$. Shifting the center by five complements the ball,
so the centers are antipodes. Index ten columns by antipodal pairs,
using the ball indicator at either member. The three edge types have
labels, respectively, with subscripts modulo five,
\[
 \{u_{i-2},v_{i-2}\},\qquad \{v_{i-1},v_{i+1}\},\qquad
 \{u_{i-2},u_{i-1}\}.
\]
These are the edges of $G(5,2)$. Antipodes have complementary words
and each edge changes two bits. Thus~\eqref{antid} gives
\[
 10\le\Ham(p(x),p(y))+\Ham(p(y),p(\bar x))
 \le 2\bigl(d(x,y)+d(y,\bar x)\bigr)=10,
\]
proving~\eqref{scale}.

Finally, for a cubic vertex-transitive graph of order $n$ with
$m$ nonconstant columns in~\eqref{scale},
$1+\lceil\log_2 n\rceil\le m\le\lfloor3n/g\rfloor$.
The lower bound counts even words. If both shores of a column cut
contain cycles, its boundary has size at least $g$ by
\cite[Theorem~17]{NS}. Otherwise a shore is a tree by convexity.
With $s$ vertices it has $s+2\ge3$ boundary edges. A vertex of
degree at most one in it has two neighbors across the cut, adjacent
by convexity of the opposite shore. Thus $g=3$ in this case.
Summing gives $mg\le2|E(G)|=3n$.

\end{document}